\pdfoutput=1
\documentclass[11pt,reqno]{amsart}
\usepackage{amsmath,amssymb,mathtools,booktabs,array,placeins}
\usepackage[margin=1.08in]{geometry}
\usepackage[hidelinks]{hyperref}
\newcommand{\pubacknowledgements}{%
  \section*{Acknowledgements}
  This work was carried out with an agentic workflow in which the large language
  models ChatGPT (OpenAI) and Claude (Anthropic) were used as tools for developing
  and checking the arguments and for preparing the Lean formalization. The authors
  are responsible for the content of the paper. Maidenhead was used for
  communication during this work. We are grateful to A.~Atkarskaya,
  E.~Rips and K.~Tent, on whose construction this paper is built.
}

\newtheorem{theorem}{Theorem}[section]
\newtheorem{proposition}[theorem]{Proposition}
\newtheorem{lemma}[theorem]{Lemma}
\newtheorem{corollary}[theorem]{Corollary}
\newtheorem*{theoremA}{Theorem A}
\newtheorem*{theoremB}{Theorem B}
\newtheorem*{theoremC}{Theorem C}
\theoremstyle{definition}
\newtheorem{definition}[theorem]{Definition}

\newcommand{\can}{\operatorname{can}}
\newcommand{\Can}{\mathrm{Can}}
\newcommand{\Rel}{\mathrm{Rel}}
\newcommand{\Cycl}{\mathrm{Cycl}}
\newcommand{\SCan}{\mathrm{SCan}}
\newcommand{\nc}[1]{\langle\!\langle #1\rangle\!\rangle}
\newcommand{\idea}{\noindent\emph{Idea of the proof.}\ }

\begin{document}
\title[Free Burnside groups of odd exponent I: an outline]{The free Burnside groups of odd exponent~I.\\ Exponents at least 449: an outline of the proof}
\author{Mariia Matveeva}
\author{Alexei Miasnikov}
\author{Vlad Stepanov}
\thanks{V.~Stepanov co-developed Maidenhead, the collaboration system used for communication in this work (Section~\ref{sec:tools}); his contribution concerns this system rather than the mathematics of the paper.}
\date{}
\begin{abstract}
We give an overview of the proof that the free Burnside group $B(m,n)$ is infinite for $m\ge2$ and every odd $n\ge449$.
The proof follows the construction of canonical forms by Atkarskaya, Rips and Tent, who obtained the bound $557$; their nesting constant $\tau=15$ is replaced by $\tau=12$.
For this value three statements of their induction step need new proofs: the induction hypothesis on powers of non-relators, a bound on the periodic shifts of a long periodic subword inside a power, and a statement on three pieces covering a power.
We state these three statements precisely, explain how the theorem is reduced to them, describe the idea of each proof, and say where every detailed proof can be found.
An appendix lists the inconsistencies in the paper of Atkarskaya, Rips and Tent that we found when formalizing it in Lean, with a counterexample at rank two.
\end{abstract}
\maketitle

\section{Introduction}\label{sec:intro}

\subsection{The theorem}
Let $F$ be the free group on $x_1,\dots,x_m$. The free Burnside group of rank $m$ and exponent $n$ is
\[
 B(m,n)=F/\nc{w^n : w\in F}.
\]
\begin{theorem}\label{thm:main}
If $m\ge2$ and $n\ge449$ is odd, then $B(m,n)$ is infinite.
\end{theorem}
Novikov and Adian proved that $B(m,n)$ is infinite for $m\ge2$ and odd $n\ge4381$ \cite{na}, and Adian lowered the bound to odd $n\ge665$ \cite{adian}.
Ol'shanskii gave a geometric proof for odd $n>10^{10}$ based on van Kampen diagrams \cite{ol}.
The case of even exponents was treated by Ivanov \cite{iv}, who proved that $B(m,n)$ is infinite for $n>2^{48}$, and by Lysenok \cite{lys}, who improved the bound in the even case to $n\ge8000$; we quote these bounds as they are quoted in \cite{art}.
Atkarskaya, Rips and Tent \cite{art}, whom we abbreviate ART, gave a new proof for odd exponents by constructing canonical forms for the elements of $B(m,n)$; their Theorem~2.1 states that $B(m,n)$ is infinite for $m\ge2$ and odd $n\ge557$.
We use the terminology of ART and follow their main ideas, but there are significant changes: several arguments of ART had to be completed or replaced (Section~\ref{subsec:inconsistencies} and Appendix~\ref{app:art}), and three statements of the induction step need new proofs for the smaller nesting constant (Section~\ref{subsec:again}).

The complete proof of Theorem~\ref{thm:main} is given in \cite{full}; it has 134 pages.
The present paper is an outline of that proof.
It states every statement on which the proof rests, explains in each case the one idea that makes the statement true, and says where the details are.
It contains no detailed proofs.
We assume that the reader knows the paper of ART, and we write in their language throughout; Section~\ref{sec:art} recalls it.
The dictionary in Section~\ref{sec:where} relates the terms of \cite{full} to the terms used here.

\subsection{Inconsistencies in the paper of ART}\label{subsec:inconsistencies}
The paper of ART contains a number of inconsistencies.
Some steps of the induction are only indicated, some estimates are asserted without a derivation, one auxiliary statement, \cite[Remark~7.8]{art} in the form in which it is used in \cite[Lemma~7.9]{art}, is false at rank two, and the arguments that rest on it do not cover all periods at that rank; there are also a number of misprints in indices and constants.
Appendix~\ref{app:art} lists the main points, gives the counterexample and explains what it breaks.

We first tried to formalize the proof of ART in Lean~4 as it is printed, and this failed: at several steps the printed argument could not be carried through.
We had to supply the missing arguments and to replace the ones that do not work.
After these changes we reproduced the result of ART in Lean: the theorem \texttt{BurnsideOdd.Odd557.burnside\_infinite\_odd\_557} in the repository \url{https://github.com/ai-math-edu-lab/BurnsideOdd} states that $B(m,n)$ is infinite for $m\ge2$ and odd $n\ge557$, with the constants of ART.
So Theorem~2.1 of ART stands, with its bound $557$.

Following the approach of ART, with the corrections of Appendix~\ref{app:art} and with the further changes described in Section~\ref{subsec:again}, we prove Theorem~\ref{thm:main}.
The proof is complete, for every odd $n\ge449$, both in writing \cite{full} and in Lean (Section~\ref{sec:formal} and \url{https://github.com/ai-math-edu-lab/BurnsideOdd}).

\subsection{The approach of ART}
ART construct, by induction on a \emph{rank} $i\ge0$, pairwise disjoint sets $\Rel_i$ of \emph{relators}, which are $n$-th powers of primitive words, and maps $\can_i$ which choose in every coset of $\nc{\Rel_0,\dots,\Rel_i}$ one reduced word, its \emph{canonical form of rank~$i$}.
Rank~$1$ takes care of the $n$-th powers of the letters; a primitive word $x$ gives a relator $x^n$ of rank $r$ if, roughly speaking, the periodic subwords nested in $x$ belong to relators of smaller rank.
The depth of the nesting is governed by one constant $\tau$: a subword $a^\tau$ counts as periodic, and shorter powers do not.
The canonical form of rank $r$ of a word which is canonical of rank $r-1$ is obtained by \emph{turns}: a maximal subword $u$ which is part of a power of $a$, where $a^n\in\Rel_r$, is replaced by its complement $a^{-n}\cdot u$ in the relator, and the result is made canonical of rank $r-1$ again.
A subword containing far less than half of the relator is kept and a subword containing far more than half is turned.
For the subwords near one half the two alternatives interact with the alternatives of the neighbouring subwords, and the heart of the construction is a \emph{decision process} which makes all choices at once, in such a way that the result depends only on the element of the group of rank $r$.

The induction carries thirteen hypotheses, IH~1--IH~13.
The most important of them describe products and powers.
The \emph{canonical triangle hypothesis} IH~10 says that the canonical form of a product $A\cdot B$ of two canonical words differs from $A$ and $B$ only near the place where they are multiplied, in a subword which contains no $\tau$-th power of a non-relator.
IH~11 says that canonical words containing the same power $A^\tau$ of a non-relator can be recombined at this power, and IH~13 describes the canonical forms of the powers $A^M$.
When the construction is carried through all ranks, the canonical forms stabilize, the union of the sets $\Rel_i$ generates the same normal subgroup as all $n$-th powers, and cube-free words are canonical of every rank.
Since there are infinitely many cube-free words in two letters, $B(m,n)$ is infinite.

\subsection{Where the bound comes from}
Two places in the construction of ART tie the exponent to $\tau$.
The decision process uses two thresholds $\lambda_1>\lambda_2$ with $n-(11\tau+5)\ge\lambda_1$, $\lambda_2\ge\frac n2+5\tau+2$ and $\lambda_1-\lambda_2\ge2\tau+1$, which is possible only if $n\ge36\tau+16$.
In the proof of IH~13 a word is replaced step by step by a conjugate for which a certain quantity decreases by more than $n-36\tau-16$ \cite[proof of Lemma~7.25]{art}, and the argument needs that this number is not negative.
Since $36\tau+16$ is even, the method needs $n\ge36\tau+17$ for odd $n$, which is $557$ for $\tau=15$ and $449$ for $\tau=12$.
The value of $\tau$ itself is also used: in Section~7 of ART the value $\tau=15$ is used numerically.

\subsection{What has to be proved again for \texorpdfstring{$\tau=12$}{tau = 12}}\label{subsec:again}
Three arguments of ART use the numerical value of $\tau$.
\begin{enumerate}
\item In the proof of \cite[Corollary~7.13]{art} the decision for a periodic subword inside a power $C^N$ is shown to depend on thirteen consecutive periods only; the argument uses $\tau\ge13$.
This is the basis of \cite[Corollary~7.16]{art}, that is, of IH~11 for rank $r$, and of \cite[Corollary~7.14]{art}, which is used for IH~13.
\item \cite[Lemma~7.18]{art} states that a power $C^N$ which is covered in a certain way by three pieces has $N<\tau=15$.
\item In the proof of \cite[Proposition~7.19]{art}, which gives IH~10, a subword of a power $V^N$ is shown to have at most $11$ periodic shifts in a certain position, which gives $N\le13<15$.
\end{enumerate}
For $\tau=12$ the power in question is $V^{12}$, and none of the three arguments applies.
The three statements are nevertheless true for $\tau=12$ and odd $n\ge449$, in the forms stated as Theorems~A, B and~C in Section~\ref{sec:reduction}, and Theorem~\ref{thm:main} follows from them by the remaining arguments of ART.
The proofs of Theorems~B and~C are the main part of \cite{full}.
They rest on one principle.
In the canonical form of a product $A\cdot B$ the subword between the unchanged parts of $A$ and $B$ consists of pieces of three kinds: subwords of sides of canonical triangles of rank $r-1$, periodic subwords left by turns, and subwords copied from $A$ or from $B$.
If a long piece is copied from $A$, then to its left a subword was turned which is not turned in $A$, since $A$ is canonical.
The decision for this subword in $A$ and in the product depends on the neighbouring text only as far as a certification sequence reaches, and a certification sequence cannot run through several consecutive periods of $V$.
Hence a copied piece contains only a few periods, and twelve periods cannot be covered.

In addition, \cite{full} proves a number of lemmas of Sections~4--6 of ART again, with all constants explicit in $\tau$ and $n$; Section~\ref{subsec:use} says exactly which results of ART are used as they are printed and which are proved in \cite{full}.

\subsection{Organization}
Section~\ref{sec:art} recalls the construction of ART and fixes the terminology.
Section~\ref{sec:param} lists the numerical parameters for $\tau=12$.
Section~\ref{sec:reduction} states Theorems~A, B and~C and the reduction of Theorem~\ref{thm:main} to them.
Section~\ref{sec:splice} outlines the proof of Theorem~A, Section~\ref{sec:high} that of Theorem~B, and Section~\ref{sec:low}, the longest, that of Theorem~C, which is divided into nine cases.
Section~\ref{sec:step} describes the induction step and the passage to all ranks.
Section~\ref{sec:where} contains a table which says, for every step, where it is proved in \cite{full}, which results of ART it relies on and where it is in the formalization, and a dictionary between the terms of \cite{full} and the terms used here.
Section~\ref{sec:formal} concerns the formalization, and Section~\ref{sec:tools} the two systems used in this work.
Appendix~\ref{app:art} lists the inconsistencies in the paper of ART.

The inequality $n\ge36\tau+17$ is used with equality for $\tau=12$, $n=449$ in several places (Section~\ref{sec:param}); to lower the exponent further one has to lower $\tau$, which we do not discuss here.

\section{The construction of ART}\label{sec:art}
We recall the notions of \cite{art} which are needed to state our results.
All notions of this section are those of ART, with the same names and symbols, except for the words \emph{root of rank $r$}, \emph{long occurrence} and \emph{$\tau$-th power of rank $r$}, which abbreviate expressions of ART, and the notation $C[s,t)$.
Numbers of definitions and results of ART are those of the version cited.
Throughout the paper $\tau=12$ and $n\ge36\tau+17$ $(=449)$ is odd; we write bounds as expressions in $\tau$ and $n$ and add the value for $\tau=12$ in parentheses where it helps.

\subsection{Words}
A \emph{word} is a finite sequence of letters $x_j^{\pm1}$; it is \emph{reduced} if it contains no subword $xx^{-1}$.
We write $A\cdot B$ for the product in $F$ and $AB$ if there is no cancellation in $A\cdot B$; in $A\cdot B$ with $A=A'X$, $B=X^{-1}B'$ and $A'B'$ reduced, $X\cdot X^{-1}$ is the \emph{maximal cancellation}.
Equality $=$ is equality of reduced words, and $\equiv$ modulo a normal subgroup is equality in the quotient.
A reduced word $w\ne1$ is \emph{primitive} if it is not a proper power, and $w$ \emph{cyclically contains} $A$ if $A$ is a subword of a cyclic shift of $w$.
An \emph{occurrence} of $U$ in $A$ is a subword together with its position; it is \emph{properly contained} in $A$ if it is neither a prefix nor a suffix of $A$.
For a word $C$ and integers $0\le s\le t\le|C|$ we write $C[s,t)$ for the occurrence in $C$ which begins after the first $s$ letters and has length $t-s$; we call $s$ its \emph{starting position}.
An occurrence is \emph{to the left} of another one if its starting position is smaller.

\subsection{Canonical forms, relators and the induction hypotheses}
The construction is by induction on the rank.
At \emph{stage $r$} the following objects are given for $i=0,\dots,r-1$: sets $\Rel_i$ of relators, with $\Rel_0=\{1\}$; maps $\can_i$ on words; and the sets $\Can_i=\{\can_i(w)\}$ of canonical words of rank $i$, where $\Can_{-1}$ is the set of all words and $\Can_0$ the set of reduced words.
The quotient $F/\nc{\Rel_0,\dots,\Rel_i}$ is the \emph{group of rank $i$}.

A reduced word $u$ is a \emph{fractional power} of $a$ if it is a subword of $a^k$ for some $k\in\mathbb Z$; then $\Lambda_a(u)=|u|/|a|$.
It is a \emph{fractional power of rank $i$} if $a^n\in\Rel_i$, and its \emph{$\Lambda_i$-measure} is $\Lambda_i(u)=\Lambda_a(u)$; by IH~5 below the relator is unique when $\Lambda_i(u)\ge\tau+1$ \cite[Definition~3.1 and Remark~4.13]{art}.
Such a word is written $u=a^ka_1$ with $a=a_1a_2$.
A reduced word is \emph{$\alpha$-free of rank $i$} if it has no subword $a^\alpha$ with $a^n\in\Rel_i$, and \emph{$\alpha$-free modulo rank $i$} if it has no subword $a^\alpha$ with $a$ primitive and $a^n\notin\Rel_1\cup\dots\cup\Rel_i$.
A \emph{canonical triangle of rank $i$} is a triple $(D_1,D_2,D_3)$ of words with $D_1\cdot D_2\cdot D_3^{-1}\equiv1$ modulo $\nc{\Rel_0,\dots,\Rel_i}$ whose \emph{sides} $D_j$ are $\tau$-free modulo rank $i$.
(In \cite[Definition~3.6]{art} the index is printed as $i+1$; the form with $i$ is the one which ART use, for example in their Proposition~7.19, and it is the one used in \cite{full}. By IH~3 it implies that the sides are $\tau$-free of rank $i+1$.)

A word $A$ is \emph{cyclically canonical of rank $i$}, $A\in\Cycl_i$, if for $i=0$ it is cyclically reduced, and for $i\ge1$ it is cyclically reduced, $A^\tau$ is a subword of a word of $\Can_i$, and $A=A_1^K$ with $A_1$ primitive and $A_1^n\notin\Rel_0\cup\dots\cup\Rel_i$ \cite[Definition~4.2]{art}.
The relators are defined by \cite[Section~4.3]{art}
\begin{align*}
 \Rel_1&=\{x^n\in\Cycl_0 : |x|=1\},\\
 \Rel_2&=\{x^n\in\Cycl_1 : x\text{ primitive},\ |x|>1,\ x\text{ does not cyclically contain }a^\tau\text{ for }a\in\Cycl_0\setminus\{1\}\},
\end{align*}
and, for $r\ge3$, $\Rel_r$ is the set of all $x^n\in\Cycl_{r-1}$ with $x$ primitive such that, whenever $x$ cyclically contains $a^\tau$ with $a\in\Cycl_0$ primitive, $a^n\in\Rel_1\cup\dots\cup\Rel_{r-1}$.
We call a primitive word $a$ with $a^n\in\Rel_r$ a \emph{root of rank $r$}.

The induction hypotheses are the following statements for $i\le r-1$ \cite[Section~3]{art}.
\begin{description}
\item[IH 1, 2] $\can_i$ is uniquely defined on $\Can_{i-1}$, $\Can_i=\{\can_i(w):w\in\Can_{i-1}\}$ and $\Can_i\subseteq\Can_{i-1}$.
\item[IH 3] The sets $\Rel_i$ are closed under cyclic shifts and inverses, pairwise disjoint, and consist of $n$-th powers of primitive words.
\item[IH 4] If $A\in\Can_{i-1}$ contains no fractional power of rank $i$ of $\Lambda_i$-measure $>\frac n2-5\tau-2$, then $A\in\Can_i$.
\item[IH 5] If $x^n\in\Rel_i$, $y^n\in\Rel_j$, $i\le j$, have a common prefix $c$, then $|c|<2|y|$ if $i<j$, and $|c|<\min\{(\tau+1)|x|,2|y|\}$ if $i=j$, $x\ne y$ and $|x|\le|y|$.
\item[IH 6, 7] $\can_i(A)=A$ for $A\in\Can_i$, and $\can_i(A^{-1})=\can_i(A)^{-1}$.
\item[IH 8] $A\equiv B$ modulo $\nc{\Rel_0,\dots,\Rel_i}$ if and only if $\can_i(A)=\can_i(B)$.
\item[IH 9] No non-empty subword of a word of $\Can_i$ equals $1$ in the group of rank $i$.
\item[IH 10] For $A,B\in\Can_i$ there is a canonical triangle $(D_1,D_2,D_3)$ of rank $i$ with
\[
 A=A'D_1X,\qquad B=X^{-1}D_2B',\qquad \can_i(A\cdot B)=A'D_3B',
\]
where $X\cdot X^{-1}$ is the maximal cancellation. Moreover, if $i\ge1$ and $A=A''E_1X$, $B=X^{-1}E_2B''$, $\can_{i-1}(A\cdot B)=A''E_3B''$ is the decomposition of rank $i-1$, then $A'$ is a prefix of $A''$, $B'$ is a suffix of $B''$, and $D_1=E_1$, $D_2=E_2$ imply $D_3=E_3$.
\item[IH 11] If $L_1A^\tau R_1$ and $L_2A^\tau R_2$ are in $\Can_i$, where $A$ is primitive and $A^n\notin\Rel_0\cup\dots\cup\Rel_i$, then $L_1A^NR_2\in\Can_i$ for all $N\ge\tau$.
\item[IH 12] Every prefix $A_1$ of a word of $\Can_i$ has a canonical triangle $(D_1,1,D_3)$ of rank $i$ with $A_1=A_1'D_1$ and $\can_i(A_1)=A_1'D_3$.
\item[IH 13] If $A^n\notin\nc{\Rel_0,\dots,\Rel_i}$, there are integers $K$, $M_0$ (we may and do assume $K\le M_0$) and words $W$, $Z$, $\widetilde A$, where $\widetilde A$ is conjugate to $A$ in the group of rank $i$, such that $\can_i(A^M)=W\widetilde A^{M-K}Z$ for all $M\ge M_0$.
\end{description}
For every pair $A,B\in\Can_i$ we fix one canonical triangle as in IH~10 and call it the \emph{chosen} canonical triangle; ART prove its existence, and a fixed choice makes the decomposition $A'D_3B'$ well defined.
For rank~$1$ the canonical words are the reduced words all of whose maximal powers $x^e$ of a letter have $|e|\le\frac{n-1}2$, and the sides of the chosen triangles are powers of one letter.

\subsection{Maximal occurrences and turns}
From now on a stage $r\ge2$ is fixed, and all words considered are in $\Can_{r-1}$.
Let $A=LuR\in\Can_{r-1}$, where $u=a^ka_1$ is a fractional power of rank $r$, $a^n\in\Rel_r$, $a=a_1a_2$.
The occurrence $u$ is a \emph{maximal occurrence of rank $r$} in $A$ if it is not properly contained in another occurrence of a fractional power of rank $r$ \cite[Definition~4.14]{art}.
An occurrence of rank $r$ of $\Lambda_r$-measure $\ge\tau+1$ is contained in a unique maximal occurrence \cite[Corollary~4.18]{art}, and two different maximal occurrences of rank $r$, with roots $a$ and $b$, $|a|\le|b|$, have a common part of length less than $\min\{(\tau+1)|a|,2|b|\}$ \cite[Corollaries~4.12 and~4.19]{art}.
The \emph{complement} of $u$ is $v=a^{-n}\cdot u$, and the \emph{turn} of $u$ in $A$ is
\[
 A=LuR\ \longmapsto\ B=\can_{r-1}(LvR)
\]
\cite[Definition~4.21]{art}. The words $A$ and $B$ are equal in the group of rank $r$.
The result of a turn is described by \cite[Lemma~4.25]{art}: $B=L'Q\widetilde R$ with $L'$ a prefix of $L$ and $\widetilde R$ a suffix of $uR$, and one of four cases, Types~1--4, occurs.
The turn is of \emph{Type~1} if $B=LvR$. It is of \emph{Type~2} if
\[
 B=L'D_3v'E_3R',\qquad L=L'D_1,\quad R=E_2R',\quad v=D_2v'E_1,\quad v'\ne1,
\]
with canonical triangles $(D_1,D_2,D_3)$ and $(E_1,E_2,E_3)$ of rank $r-1$; the word $v'$ is the \emph{remainder} of $v$.
This is the case whenever $\tau\le\Lambda_r(u)\le n-2\tau$, and then $\Lambda_r(v')>\Lambda_r(v)-2\tau$.
In Types~3 and~4 no remainder of $v$ is left: $Q$ is a side, or a non-empty prefix of a side followed by a side, and it is $(3\tau+1)$-free of rank $r$.
If $\Lambda_r(v')\ge\tau+1$, the maximal occurrence $\widehat v$ containing $v'$ in $B$ is defined; for $\tau\le\Lambda_r(u)<n-(3\tau+1)$ the turn of $\widehat v$ in $B$ gives back $A$ \cite[Lemma~4.33]{art}.
After a turn of $u$, another maximal occurrence $z$ of $A$ whose remaining part has $\Lambda_r$-measure $\ge\tau+1$ has a \emph{corresponding} occurrence in $B$, the maximal occurrence containing that part \cite[Convention~4.39]{art}; if $\Lambda_r(u)\ge\tau+1$, $\Lambda_r(z)\ge3\tau+2$ and the turn of $u$ is of Type~2 with $\Lambda_r(v')\ge\tau+1$, it changes the $\Lambda_r$-measure of $z$ by less than $\varepsilon=2\tau+1$ $(=25)$ \cite[Lemma~4.44, Remark~4.46]{art}.

We call a maximal occurrence of rank $r$ of $\Lambda_r$-measure $\ge5\tau+3$ $(=63)$ a \emph{long occurrence}.
The number $5\tau+3=\tau+1+2\varepsilon$ is chosen so that a long occurrence still contains $\tau+1$ periods after both its neighbours have been turned.

\subsection{Stable sequences, semicanonical forms and seam turns}
Two maximal occurrences $u_1,u_2$ of rank $r$ in $A=Lu_1Wu_2R$ are \emph{isolated} if $W$ contains an occurrence of $a^\tau$ with $a^n\in\Rel_r$, and \emph{close neighbours} otherwise; if $\tau\le\Lambda_r(u_1)\le n-2\tau$, turning $u_1$ does not change an occurrence isolated from it \cite[Definition~4.40, Lemma~4.42]{art}.
They are \emph{essentially non-isolated} if there are $f_1\in\{u_1,v_1\}$ and $f_2\in\{u_2,v_2\}$ such that turning $f_i$ in $L'\ulcorner f_1f_2\urcorner R'$ does not leave $f_j$ invariant, for $\{i,j\}=\{1,2\}$ \cite[Definition~4.40]{art}.
We call an occurrence of $a^\tau$ with $a^n\in\Rel_r$ a \emph{$\tau$-th power of rank $r$}.
A sequence of maximal occurrences is \emph{stable} if it satisfies Conditions (c1) and (c2) of \cite[Proposition~4.54]{art} (see \cite[Definition~4.55]{art}); the members of a stable sequence can be turned in any order, with the same result \cite[Proposition~4.54]{art}. The occurrences $u$ with $5\tau+3\le\Lambda_r(u)\le n-8\tau-3$ in a word form a stable sequence \cite[Remark~4.56]{art}.
For a stable sequence $u_1,\dots,u_t$ in $A=L\ulcorner u_1\dots u_t\urcorner R$ a \emph{choice of sides} $f_i\in\{u_i,v_i\}$ determines the word $L'\ulcorner f_1\dots f_t\urcorner R'$ obtained by turning those $u_i$ for which $f_i=v_i$.

A word is \emph{$\kappa$-bounded of rank $r$} if all its occurrences of rank $r$ have $\Lambda_r$-measure $\le\kappa$, and $\SCan_{\kappa,r}$ is the set of $\kappa$-bounded words of $\Can_{r-1}$, the \emph{$\kappa$-semicanonical} words \cite[Definition~4.63]{art}.
Let $Z=L'QR'\in\Can_{r-1}$ be the result of a turn in which $Q$ is $(3\tau+1)$-free of rank $r$, or let $Z=\can_{r-1}(A\cdot C)=A'QC'$ with $Q$ $\tau$-free of rank $r$, and suppose that $L'$, $R'$, respectively $A'$, $C'$, are $\kappa$-bounded of rank $r$.
If $Z$ contains a unique maximal occurrence of $\Lambda_r$-measure $\ge\kappa+\varepsilon$, this occurrence is called the \emph{seam occurrence} (with respect to $\kappa$), and its turn a \emph{seam turn} \cite[Definition~4.64]{art}.
For $\kappa\ge\frac n2+\tau$ and $A,C\in\SCan_{\kappa,r}$ the word $\can_{r-1}(A\cdot C)$ is in $\SCan_{\kappa+\varepsilon,r}$ unless it contains a seam occurrence \cite[Lemma~4.66]{art}, and for $\frac n2+\tau\le\kappa\le n-7\tau-3$ repeated seam turns lead from $\can_{r-1}(A\cdot C)$ to a word of $\SCan_{\kappa+3\tau+1,r}$ \cite[Lemma~4.70]{art}.
With $\lambda=\frac n2+3\tau+1$ every $A\in\Can_{r-1}$ has a \emph{$\lambda$-semicanonical form of rank $r$}, that is, a word of $\SCan_{\lambda,r}$ equal to $A$ in the group of rank $r$ \cite[Corollary~4.72]{art}.

\subsection{Certification sequences, the decision process and \texorpdfstring{$\can_r$}{can r}}
Put $\mu=n-8\tau-3$ and fix thresholds
\[
 \lambda_1=n-(11\tau+5),\qquad\lambda_2=\tfrac n2+5\tau+2,\qquad\text{so that }\lambda_1-\lambda_2=\tfrac n2-16\tau-7\ \ge\ \varepsilon ,
\]
and a sequence $m:\mathbb N\to\{1,2\}$ containing no block of the form $BBb$, where $b$ is a non-empty initial segment of $B$ \cite[Sections~5.1 and~5.3]{art}.
(ART allow any $\lambda_1,\lambda_2$ in the range stated in Section~\ref{sec:intro}; we take the extreme values. In \cite{full} the sequence is $m(j)=2$ if the sum of the binary digits of $j+2$ is odd and $m(j)=1$ otherwise; no three consecutive values of it are equal.)

Let $A\in\SCan_{\mu,r}$ and let $u$ be a long occurrence in $A$.
A \emph{certification sequence in $A$ to the right of $u$} is a sequence $(u=u_0,u_1,\dots,u_t)$, $t\ge1$, of consecutive long occurrences of $A$ together with a choice of sides $f_i\in\{u_i,v_i\}$, exhibited by the \emph{witness} $W=L'\ulcorner f_0f_1\dots f_t\urcorner R'$, such that:
(1) $u_1$ is essentially non-isolated from $u_0$;
(2) $\Lambda_r(f_i)\le\lambda_{m(i)}$ in $W$ for $1\le i\le t$;
(3) turning $f_0$ in $W$ does not decrease $\Lambda_r(f_1)$, and $f_0=u_0$ if it does not change it;
(4) for $2\le i\le t$, turning $f_i$ in $W$ makes $\Lambda_r(f_{i-1})>\lambda_{m(i-1)}$;
(5) the inequality (2) for $f_t$ remains true when the next long occurrence to the right of $u_t$ is turned.
The sequence \emph{certifies} the side $f_1$ of $u_1$.
In an \emph{un-certification sequence} the inequalities for $f_t$ in (2) and (5) are reversed.
We refer to \cite[Definition~5.3 and Remark~5.4]{art} for the exact formulation; sequences to the left are defined by inverses.
For each side $f_1$ there is exactly one certification or un-certification sequence \cite[Lemma~5.6]{art}.
A sequence $(u_0,\dots,u_t)$ to the right of $u$ remains a sequence of the same kind, with the same choices of sides, when the word is changed behind a subword $a^\tau M_0b^\tau$, $a^n,b^n\in\Rel_r$, which follows $u_t$ (before or after the turn of $u_t$), provided that the measure of $f_t$ in the witness differs from $\lambda_{m(t)}$ by at least $\varepsilon$; otherwise a strong separation word in the sense of \cite[Definition~4.40]{art} is needed in place of $a^\tau M_0b^\tau$ \cite[Lemma~5.10]{art}.
For $A=LuMR\in\SCan_{\mu,r}$ and $\frac n2-5\tau-2<\Lambda_r(u)<\frac n2+5\tau+2$, the subword $uM$ is a \emph{right context} for $u$ if every certification or un-certification sequence to the right of $u$ is properly contained in $uM$ and, for every $A'=LuMR'\in\SCan_{\mu,r}$, the corresponding occurrences form such a sequence in $A'$ for the same $f_1$ \cite[Definition~5.11]{art}.

For a long occurrence $u$ let $\widetilde u$ and $\widetilde v$ be the shortest occurrences corresponding to $u$ and to $\widehat v$ when the neighbours of $u$ are turned according to their certified sides.
The \emph{winner side} of $u$ is the shorter of the two; if they have equal length, it is determined by comparing two finite sets of words $\mathcal U$, $\mathcal V$ attached to the relator in the order deglex \cite[Definition~5.16]{art}.
The \emph{decision process} turns exactly those maximal occurrences of $A$ of $\Lambda_r$-measure $\ge\frac n2-5\tau-2$ whose winner side is the complement; its result is $\can_r(A)$ (\cite[Definition~5.18]{art}; the definition is printed for $A\in\SCan_{\lambda,r}$ and is used for $A\in\SCan_{\mu,r}$ in \cite[Lemma~5.19, Proposition~5.20]{art}).
An occurrence of $\Lambda_r$-measure $\le\frac n2-5\tau-2$ is never turned and one of $\Lambda_r$-measure $\ge\frac n2+5\tau+2$ is always turned \cite[Lemma~5.12]{art}; $\can_r(A)\in\SCan_{\lambda,r}$ \cite[Lemma~5.19]{art}; and $\can_r(A)=\can_r(A')$ if $A\mapsto A'$ is a turn inside $\SCan_{\mu,r}$ \cite[Proposition~5.20]{art}.
For arbitrary $A\in\Can_{r-1}$ one chooses a $\lambda$-semicanonical form $A'$ of rank $r$ and puts $\can_r(A)=\can_r(A')$ \cite[Definition~6.21]{art}; Section~6 of ART shows that this does not depend on $A'$, by introducing an auxiliary group structure on classes of semicanonical words.

\subsection{The induction step in ART}\label{subsec:artstep}
Table~\ref{tab:ih} lists where ART prove the induction hypotheses for rank $r$.
\begin{table}[ht]
\centering\small
\begin{tabular}{@{}l>{\raggedright\arraybackslash}p{0.62\textwidth}@{}}\toprule
Hypothesis for rank $r$ & Result of ART \\ \midrule
all hypotheses for rank $0$ & Proposition~4.1\\
IH~3; IH~5 & Lemma~4.5; Corollary~4.12\\
IH~4 & Lemma~5.12\\
IH~6, IH~8 & Proposition~6.24\\
IH~1--IH~8 & Proposition~6.25\\
IH~9 & Corollary~6.28\\
IH~11 & Corollary~7.16 (from Lemma~7.10, Corollaries~7.11--7.13, Remark~7.15, Lemma~7.17)\\
IH~10 & Corollary~7.20 (from Lemma~7.18, Proposition~7.19)\\
IH~12 & ART contain no statement that it holds for rank $r$\\
IH~13 & Proposition~7.26 (from Corollary~7.14, Lemmas~7.21--7.25)\\ \bottomrule
\end{tabular}
\caption{The induction step in ART.}\label{tab:ih}
\end{table}
Section~7 of ART concerns powers.
Let $A=LX^KX_1R\in\Can_{r-1}$, where $X$ is primitive, $X^n\notin\Rel_r$ and $X_1$ is a prefix of $X$, and let $u$ be a maximal occurrence of rank $r$ in $X^KX_1$.
A \emph{periodic shift} of $u$ is an occurrence obtained by shifting $u$ by a multiple of $|X|$ inside $X^KX_1$ \cite[Definition~7.1]{art}.
The chain of arguments is as follows.
Two members $u_i,u_j$, $i,j\ge1$, of a certification sequence with $\Lambda_r(u_i)=\Lambda_r(u_j)$, in particular two members which are periodic shifts of each other, have the same choice of side (for the last member under an additional condition) \cite[Lemma~7.4]{art}, and members other than the first and the last which have equal measures in the witness have equal values of the sequence $m$ \cite[Remark~7.5]{art}.
Since $m$ has no block $BBb$, a certification sequence $(u_0,\dots,u_t)$ contains at most three periodic shifts of one of its members which are different from $u_0$ and $u_t$, and a power contained in it has at most five or six periods \cite[Lemma~7.10, Corollary~7.11]{art}.
Therefore six or seven periods after $u$ form a right context for $u$ \cite[Corollary~7.12]{art} and the decisions inside a power repeat periodically \cite[Corollary~7.13]{art}; IH~11 follows \cite[Remark~7.15, Corollary~7.16, Lemma~7.17]{art}.
Moreover $\can_r(LC^NR)=\widetilde LY^{N-\gamma}\widetilde R$ with $\gamma$ independent of $N$ \cite[Corollary~7.14]{art}, which is used for IH~13.
For IH~10 the product $\can_r(A\cdot B)$ is written as $A_1'M_3B_1'$, and \cite[Proposition~7.19]{art} states that $M_3$ is $\tau$-free modulo rank $r$; a power $V^N$ in $M_3$ is excluded by the count of periodic shifts and by \cite[Lemma~7.18]{art}.
Finally \cite[Section~8]{art} shows that the canonical forms stabilize and that $A,B$ are equal in $B(m,n)$ if and only if their limit canonical forms coincide \cite[Theorem~8.1]{art}.

\subsection{The use of ART in the complete proof}\label{subsec:use}
The definitions of Sections~3--6 of ART are used without change, with the fixed choices of $\lambda_1$, $\lambda_2$ and $m$ stated above.
The results of ART are used in \cite{full} in three ways.

\emph{Used as printed, with the proofs of ART, which are valid for $\tau=12$ and $n\ge449$}: Proposition~4.1, Lemmas~4.5 and~4.9, Corollaries~4.11 and~4.12, Lemma~4.71, Corollary~4.72, Lemma~4.73, Lemmas~5.12, 5.15 and~5.19, the results of Section~6 other than those named below (in particular Corollary~6.20, Propositions~6.24, 6.25 and Corollary~6.28), Lemma~7.17, Lemmas~7.21--7.24, the assembly of Proposition~7.26, and Section~8.
Lemma~4.7 is used as printed for $r\ge3$; a proof is included in \cite[\S11.1]{full}.

\emph{Proved in \cite{full} in a form with explicit constants}, because the later arguments need the exact bounds or a slightly different formulation: the classification of turns (cf.~Lemma~4.25; \cite[Lemma~3.6]{full}); commutation of the turns of a stable sequence and the change of measures (cf.~Proposition~4.54, Lemmas~4.44 and~4.59; \cite[Lemmas~3.2, 3.3]{full}); the inverse turn (cf.~Lemma~4.33; \cite[Lemma~4.3]{full}); seam turns (cf.~Lemmas~4.65 and~4.70; \cite[Lemmas~4.4, 5.3, 5.4]{full}); the passage between two semicanonical forms by turns (cf.~Corollary~4.74, whose proof needs one addition, and Lemma~4.75, which is used in a corrected form; \cite[\S4, before Lemma~4.5]{full}); a turn commutes with multiplication on the right (cf.~Lemma~4.76; \cite[Lemma~4.5]{full}); existence and uniqueness of certification sequences (cf.~Lemma~5.6 and Remarks~5.5, 5.7; \cite[Lemma~4.14]{full}); their dependence on a bounded part of the word (cf.~Lemma~5.10; \cite[Lemma~11.31]{full}); the winner side of a neighbour is certified (cf.~Lemma~5.17; \cite[Lemma~4.26]{full}); invariance of $\can_r$ under turns (cf.~Proposition~5.20; \cite[Lemma~4.12]{full}); the two lemmas on the auxiliary product (cf.~Lemmas~6.9, 6.12; \cite[Lemmas~4.8, 4.11]{full}); and the statement that $\can_r$ is computed by the decision process on $\SCan_{n-(9\tau+5),r}$ (cf.~Lemma~6.22; \cite[Lemma~4.1]{full}).

\emph{Replaced by statements with new proofs}: the results of Section~7 of ART which use the value of $\tau$.
These are Lemma~7.10 and Corollaries~7.11 and~7.12 (cf.~\cite[Lemmas~6.4, 11.32, 11.33]{full}; the form of Lemma~7.10 proved there has the additional hypothesis that the first member of the sequence begins at or before the beginning of the power, and the form of Corollary~7.12 uses one more period on the left), Corollary~7.14 (\cite[Lemmas~11.38--11.40]{full}), Corollary~7.16 (Theorem~A below), Lemma~7.18 (Theorem~C), Proposition~7.19 (Proposition~\ref{prop:719} below, which is stated for the two kinds of data needed), Corollary~7.20 (\cite[Lemma~11.4]{full}) and Lemma~7.25 (\cite[Lemmas~11.12, 11.13]{full}).
ART contain no statement that IH~12 holds for rank $r$; this is proved in \cite[Lemma~11.5]{full}.

\section{The numerical parameters}\label{sec:param}
Table~\ref{tab:param} collects the constants.
The first column gives the expression in $\tau$ and $n$, the second its value for $\tau=12$.
\begin{table}[ht]
\centering\small
\begin{tabular}{@{}ll>{\raggedright\arraybackslash}p{0.47\textwidth}@{}}\toprule
Quantity & $\tau=12$ & Role \\ \midrule
$\tau$ & $12$ & sides of canonical triangles are $\tau$-free; windows are powers $V^\tau$\\\addlinespace[1.5pt]
$\tau+1$ & $13$ & uniqueness of the relator; common part of two maximal occurrences\\\addlinespace[1.5pt]
$\varepsilon=2\tau+1$ & $25$ & change of a $\Lambda_r$-measure by one turn\\\addlinespace[1.5pt]
$5\tau+3=\tau+1+2\varepsilon$ & $63$ & long occurrences\\\addlinespace[1.5pt]
$\frac n2-5\tau-2$ & $\frac n2-62$ & IH~4; never turned below this measure\\\addlinespace[1.5pt]
$\lambda=\frac n2+3\tau+1$ & $\frac n2+37$ & $\lambda$-semicanonical forms; $\can_r(A)\in\SCan_{\lambda,r}$\\\addlinespace[1.5pt]
$\lambda_2=\frac n2+5\tau+2=\lambda+\varepsilon$ & $\frac n2+62$ & lower threshold; always turned above this measure\\\addlinespace[1.5pt]
$\lambda_1=n-(11\tau+5)$ & $n-137$ & upper threshold\\\addlinespace[1.5pt]
$\lambda_1-\lambda_2=\frac n2-16\tau-7$ & $\frac n2-199$ & at least $25.5$ for $n\ge449$\\\addlinespace[1.5pt]
$\mu=n-8\tau-3$ & $n-99$ & domain $\SCan_{\mu,r}$ of the decision process in ART\\\addlinespace[1.5pt]
$n-(7\tau+4)$ & $n-88$ & bound on long occurrences in the lemmas on turns of \cite{full}\\\addlinespace[1.5pt]
$n-(9\tau+5)$ & $n-113$ & $\can_r$ is the result of the decision process on $\SCan_{n-(9\tau+5),r}$\\\addlinespace[1.5pt]
$n-(11\tau+5)$, $n-(11\tau+6)$ & $n-137$, $n-138$ & bounds for the seam-turned product (Sections~\ref{sec:low}, \ref{sec:high})\\\addlinespace[1.5pt]
$n-(10\tau+5)$ & $n-125$ & bound on the powers of a conjugate in the proof of IH~13\\\addlinespace[1.5pt]
$n-36\tau-16$ & $n-448$ & decrease in the descent for IH~13; at least $1$\\\addlinespace[1.5pt]
$\tau-1$ & $11$ & marked occurrences contained in a window (at least)\\\addlinespace[1.5pt]
$\tau-2$, $\tau-3$ & $10$, $9$ & periodic shifts in a window: existing, respectively allowed\\\addlinespace[1.5pt]
$\tau-4$, $\tau-7$ & $8$, $5$ & three-piece statement: marked occurrences, sum of capacities\\ \bottomrule
\end{tabular}
\caption{The numerical parameters.}\label{tab:param}
\end{table}

For $n=449$ the three thresholds are $\lambda=261.5$, $\lambda_2=286.5$ and $\lambda_1=312$.
The following inequalities are the ones with the least room; each of them holds for $\tau=12$ and $n=449$, and all remain true for larger odd $n$.
\begin{enumerate}
\item $\lambda_1-\lambda_2\ge25.5>\varepsilon=25$. In Lemma~\ref{lem:four} one needs more: the effect $\delta$ of one turn on a neighbour of the same root length satisfies $\delta<12.5$, and the proof uses $\lambda_1-\lambda_2-\delta>13=\tau+1$, which holds because $25.5-12.5=13$ and the bound on $\delta$ is strict.
\item $2\tau+3\tau+3\le5\tau+3$: a long occurrence which loses less than $\tau$ periods to each of two sides still has more than $3\tau+3$ periods. This is an equality.
\item $26\tau+12\le n-(10\tau+5)$, which is $324\le n-125$ and is equivalent to $n\ge36\tau+17$; it is used in the form of \cite[Lemma~7.25]{art} proved in \cite[Lemma~11.13]{full}. For $n=449$ it is an equality.
\item $2\eta+18\tau+7\le n$ for $\eta=9\tau+5$, that is $226+223=449\le n$; it is used in the second assertion of Proposition~\ref{prop:719}. For $n=449$ it is an equality.
\item $2\eta+14\tau+2\le n$ for $\eta=11\tau+5$ and $\eta=11\tau+6$, that is $444\le n$ and $446\le n$; this is the condition for the seam-turned product (Lemma~\ref{lem:seamprod}).
\item $36\tau+16\le n$, that is $448\le n$, in the bound for the number of periodic shifts in a certification sequence (Lemma~\ref{lem:coverbound}).
\item In Section~\ref{sec:high} a long occurrence of the canonical form which is the result of a turn has $\Lambda_r$-measure greater than $(9\tau+6)-(2\tau+1)=89$, and one which has become long only because a neighbour was turned has $\Lambda_r$-measure less than $(5\tau+3)+(2\tau+2)=89$. Both inequalities are strict, and the two cases exclude each other for periodic shifts of one word.
\item Bounds of the form $(\tau+2)+\tau+(\tau+1)=39<5\tau+3$ in Section~\ref{sec:low}, which say that a maximal occurrence passing through several short pieces is not long. The tightest of them are $(\tau+2)+2\tau+(2\tau+1)=63$ and $(\tau+2)+\tau+(3\tau+1)=63$ \cite[\S10.1, Lemma~10.6]{full}; in both the bound is strict, so that the $\Lambda_r$-measure is less than $5\tau+3$. When the last seam turn is of Type~4, the corresponding bound in Cases~8 and~9 is $(\tau+2)+\tau+\tau+24.5=62.5$ \cite[\S10.5]{full}.
\item $(5\tau+3)+2\varepsilon+2\tau=11\tau+5$, that is $63+50+24=137$. This identity is used with equality in Cases~8 and~9: a long occurrence whose $\Lambda_r$-measure is less than $5\tau+3+2\varepsilon=113$ for each of the four choices of sides of its two neighbours has a complement which, after the loss of fewer than $2\tau$ periods to the two sides, has $\Lambda_r$-measure greater than $n-(11\tau+5)=\lambda_1$ \cite[Lemmas~10.6--10.9]{full}.
\item The counts themselves: $8\le7$ is false (Theorem~C), $10\le9$ is false (Theorem~B), and a window contains at least $\tau-1=11$ marked occurrences while the covers of Section~\ref{sec:low} account for at most $10$.
\end{enumerate}

\section{The reduction to three statements}\label{sec:reduction}
In this section a stage $r\ge2$ is fixed: IH~1--IH~13 hold for the ranks $i\le r-1$, the set $\Rel_r$ is defined as in Section~\ref{sec:art}, and $\can_r$ is the map constructed in Sections~5 and~6 of ART.
We write $\Can_r=\can_r(\Can_{r-1})$.
The statements below are statements about this map; they are used to prove the induction hypotheses for rank $r$.
The notions introduced in Definitions~\ref{def:data}--\ref{def:proper} do not occur in ART, although all of them are implicit in the proof of \cite[Proposition~7.19]{art}.

\begin{definition}[Product data and prefix data]\label{def:data}
\emph{Product data} consist of words $A,B\in\Can_r$ and the decomposition
\[
 A=A''E_1X,\qquad B=X^{-1}E_2B'',\qquad \can_{r-1}(A\cdot B)=A''EB''
\]
given by the chosen canonical triangle $(E_1,E_2,E)$ of rank $r-1$ (IH~10 for rank $r-1$).
\emph{Prefix data} consist of a prefix $A_1$ of a word of $\Can_r$ and a decomposition $A_1=A''E_1$, $\can_{r-1}(A_1)=A''E$ with a canonical triangle $(E_1,1,E)$ of rank $r-1$ (IH~12 for rank $r-1$); in this case we put $B''=1$.
In both cases
\[
 Z=A''EB''\in\Can_{r-1}\qquad\text{and}\qquad C=\can_r(Z).
\]
\end{definition}

\begin{definition}[Middle]\label{def:middle}
Let $P$ be the longest common prefix of $C$ and $A''$, and let $Q'$ be the longest common suffix of $P^{-1}C$ and $B''$.
We write $C=PM_3Q'$ and call $M_3$ the \emph{middle} of $C$.
\end{definition}
In \cite[Proposition~7.19]{art} the same decomposition is written $C=A_1'M_3B_1'$.

\begin{definition}[Windows and marked occurrences]\label{def:window}
A \emph{window} is an occurrence of $V^\tau$ in the middle, $M_3=LV^\tau R$, where $V\in\Cycl_{r-1}$ is primitive and $V^n\notin\Rel_1\cup\dots\cup\Rel_r$.
Its starting position in $C$ is $q=|P|+|L|$.
A \emph{marked cyclic shift} of $V$ is a cyclic shift $V_0=wG$ of $V$, beginning with the $(h+1)$-st letter of $V$ for some $0\le h<|V|$, such that
\[
 w=a^ma_0,\qquad m\ge\tau,\qquad a=a_0a_1\ \text{a root of rank }r,\qquad a_1\ne1,
\]
and such that either $G=1$ or the occurrence of $w$ between the two copies of $G$ in $GwG$ cannot be prolonged to a longer fractional power of $a$.
The \emph{marked occurrences} are the occurrences of $w$ in $C$ with starting positions $z_j=q+h+j|V|$, $j\ge0$, as far as they are contained in the window.
\end{definition}
Here, following \cite[Remark~7.8]{art}, the letter $m$ denotes the exponent in $w$, and $m(j)$ always denotes the sequence of Section~\ref{sec:art}. The number of generators, which is also denoted by $m$ in $B(m,n)$, occurs below only in Theorem~\ref{thm:reduction}, in the idea of its proof, and in Section~\ref{sec:step}.
The occurrences with $0\le j\le\tau-2$ are always contained in the window, so that a window contains $\tau-1$ or $\tau$ marked occurrences.

\begin{definition}\label{def:proper}
We say that $V$ is \emph{cyclically $(\tau+1)$-free of rank $r$} if no cyclic shift of $V$ contains $c^{\tau+1}$ for a root $c$ of rank $r$.
A window \emph{contains a long occurrence properly} if some long occurrence $u$ of $C$ is a subword of the occurrence $V^\tau$ which is neither a prefix nor a suffix of it, that is, $q<s$ and $s+|u|<q+\tau|V|$ for the starting position $s$ of $u$.
\end{definition}
If $V$ has a marked cyclic shift with $m\ge\tau+1$, it is not cyclically $(\tau+1)$-free of rank $r$; if $V$ is cyclically $(\tau+1)$-free of rank $r$, every marked cyclic shift has $m=\tau$.

\begin{lemma}[cf.~\cite{art}, Remark~7.8, and \cite{full}, Lemma~11.3]\label{lem:marked}
Let $V\in\Cycl_{r-1}$ be primitive with $V^n\notin\Rel_1\cup\dots\cup\Rel_r$.
\begin{enumerate}
\item If $V$ cyclically contains $c^\tau$ for a root $c$ of rank $r$, then $V$ has a marked cyclic shift; moreover it has one with $m\ge\tau+1$, or $V$ is cyclically $(\tau+1)$-free of rank $r$.
\item If $r\ge3$, then $V$ cyclically contains $c^\tau$ for a root $c$ of rank $r$.
\end{enumerate}
\end{lemma}
Part~(2) is \cite[Lemma~4.7]{art}. For $r=2$ the alternative to (1) is that $V$ cyclically contains no $\tau$-th power of a root of rank $2$; by the definition of $\Rel_2$ it then cyclically contains $x^\tau$ for a letter $x$.

We can now state the three statements. The first is IH~11 for rank $r$.

\begin{theoremA}[Splicing; cf.~\cite{art}, Corollary~7.16]
Let $H$ be primitive and cyclically reduced with $H^n\notin\Rel_0\cup\dots\cup\Rel_r$.
If $L_1H^\tau R_1\in\Can_r$ and $L_2H^\tau R_2\in\Can_r$, then $L_1H^NR_2\in\Can_r$ for every $N\ge\tau$.
\end{theoremA}

\begin{theoremB}[Bound on periodic shifts; cf.~\cite{art}, proof of Proposition~7.19]
Consider product data or prefix data with $C\ne Z$, and a window $V^\tau$ with starting position $q$ such that $V$ has a marked cyclic shift.
Let $M\ge1$ and suppose that a word $u$ occurs as a long occurrence of $C$ at the starting positions $p+j|V|$ for $0\le j<M$, where
\[
 q<p\qquad\text{and}\qquad p+(M-1)|V|+|u|<q+\tau|V| .
\]
Then $M\le\tau-3$ $(=9)$.
\end{theoremB}

\begin{theoremC}[Three-piece statement; cf.~\cite{art}, Lemma~7.18]
Consider product data or prefix data with $C\ne Z$, a window $V^\tau$ with starting position $q$ and a marked cyclic shift $V_0=wG$, $w=a^ma_0$, of $V$.
Suppose that the window contains no long occurrence properly, and that $m\ge\tau+1$ or $V$ is cyclically $(\tau+1)$-free of rank $r$.
Then there are positions $s_0,s_1,s_2,s_3$ in $C$, indices $J_0\le J_1\le\tau-1$ and integers $l_0,l_1,l_2\ge0$ such that
\begin{enumerate}
\item $J_1-J_0\ge\tau-4$ $(=8)$ and $l_0+l_1+l_2\le\tau-7$ $(=5)$;
\item the marked occurrences with $J_0\le j<J_1$ are contained in $C[s_0,s_3)$, that is, $s_0\le z_j$ and $z_j+|w|\le s_3$;
\item $C[s_0,s_1)$ contains no occurrence of $V_0^{\,l_0}w$, $C[s_1,s_2)$ contains no occurrence of $V_0^{\,l_1}w$, and $C[s_2,s_3)$ contains no occurrence of $V_0^{\,l_2}w$.
\end{enumerate}
\end{theoremC}
In (3) an interval $C[s,s')$ with $s'<s$ is empty, and no order between $s_1$ and $s_2$ is assumed.
The numbers $l_0,l_1,l_2$ are the \emph{capacities} of the three pieces: a piece which contains no $V_0^{\,l}w$ contains at most $l$ consecutive marked occurrences.

\begin{lemma}[\cite{full}, \S2.4]\label{lem:count87}
The conclusion of Theorem~C never holds: for positions and numbers satisfying (2) and (3) one has $J_1-J_0\le l_0+l_1+l_2+2$.
Consequently Theorem~C is equivalent to the statement that, under its hypotheses, no window without a properly contained long occurrence exists.
\end{lemma}
\idea Among the marked occurrences $J_0\le j<J_1$, at most $l_0$ are contained in $C[s_0,s_1)$, at most one contains the position $s_1$ in its interior, at most $l_1$ are contained in $C[s_1,s_2)$, at most one contains $s_2$, and at most $l_2$ are contained in $C[s_2,s_3)$.
With (1) this gives $8\le7$.
\smallskip

Theorem~C is stated in the three-piece form because this is the form of \cite[Lemma~7.18]{art} and of the formalized statement; it is proved, and will be discussed in Section~\ref{sec:low}, in the equivalent form of Lemma~\ref{lem:count87}.
Theorem~B is likewise proved in a stronger form (Theorem~\ref{thm:nohigh}): a window as in Theorem~B contains no long occurrence properly.

\begin{proposition}[cf.~\cite{art}, Proposition~7.19; \cite{full}, Lemma~11.6]\label{prop:719}
Assume Theorems~B and~C at stage $r$.
For product data and for prefix data, write $C=PM_3Q'$ as in Definition~\ref{def:middle}. Then
\begin{enumerate}
\item $M_3$ is $\tau$-free modulo rank $r$;
\item if $P=A''$ and $Q'=B''$, then $C=Z$, that is, $M_3=E$.
\end{enumerate}
\end{proposition}
\idea If $C=Z$ there is nothing to prove, since $E$ is $\tau$-free modulo rank $r-1$.
Let $C\ne Z$ and suppose that $M_3$ contains $V^\tau$ with $V$ primitive and $V^n\notin\Rel_1\cup\dots\cup\Rel_r$; one may assume $V\in\Cycl_{r-1}$, so that this is a window.
Suppose first that $V$ has a marked cyclic shift.
A fractional power of rank $r$ inside a power of $V$ is shorter than $2|V|$ (Lemma~\ref{lem:length} below).
Hence, if the window contains a long occurrence $u$ properly, the periodic shifts of $u$ with starting positions $p+j|V|$, $0\le j\le\tau-3$, where $p$ is the smallest position $>q$ congruent to that of $u$ modulo $|V|$, are also properly contained in the window, and they are long occurrences because the letters before and after them are the same as for $u$.
These are $\tau-2=10$ periodic shifts, against Theorem~B.
If the window contains no long occurrence properly, Lemma~\ref{lem:marked} provides a marked cyclic shift satisfying the hypothesis of Theorem~C, and Lemma~\ref{lem:count87} gives a contradiction.
By Lemma~\ref{lem:marked} there remains the case $r=2$ with $V$ cyclically containing no $\tau$-th power of a root of rank $2$; then $V$ cyclically contains $x^\tau$ for a letter $x$, the canonical forms of rank~$1$ are explicit, and the window is excluded by following the decision process through four periods \cite[Lemmas~11.21--11.26]{full}.

For (2), suppose first $Z\in\SCan_{n-(9\tau+5),r}$. Then $C$ is the result of the decision process on $Z$.
Every occurrence turned by it is long, fewer than $\tau$ of its periods lie in $E$, and the left-most and the right-most turned occurrences change the text at their outer ends; hence $C$ cannot begin with $A''$ and end with $B''$ unless nothing is turned \cite[Lemmas~11.15--11.17]{full}.
Otherwise $Z$ contains a fractional power of rank $r$ of $\Lambda_r$-measure $>n-(9\tau+5)$, which contains $E$ since $A''$ and $B''$ are $\lambda$-bounded; for prefix data this is impossible, and for product data one seam turn is performed and the same argument is applied to its result \cite[Lemmas~11.18--11.20]{full}.
This last step uses $2(9\tau+5)+18\tau+7\le n$, which is an equality for $n=449$.
\smallskip

\begin{theorem}[Reduction]\label{thm:reduction}
Let $\tau=12$, $m\ge2$, and let $n\ge449$ be odd.
Suppose that Theorems~A, B and~C hold at every stage $r\ge2$.
Then IH~1--IH~13 hold for every rank, and $B(m,n)$ is infinite.
\end{theorem}
\idea The hypotheses for the ranks $0$ and $1$ are verified directly (\cite[Proposition~4.1]{art}; for rank $1$ the canonical form is the normal form of the free product of $m$ cyclic groups of order $n$, see \cite[\S11.1]{full}).
At a stage $r\ge2$, IH~1--IH~9 for rank $r$ follow as in Sections~4--6 of ART (Table~\ref{tab:ih}), with the lemmas listed in Section~\ref{subsec:use}.
Proposition~\ref{prop:719} gives IH~10 for rank $r$ by the argument of \cite[Corollary~7.20]{art}: it is applied to the three products $A\cdot B$, $C\cdot B^{-1}$ and $A^{-1}\cdot C$, and the three middles determine the sides of the new triangle \cite[Lemma~11.4]{full}.
IH~12 for rank $r$ follows from IH~10 for rank $r$ and from Proposition~\ref{prop:719} for prefix data \cite[Lemma~11.5]{full}.
Theorem~A is IH~11.
IH~13 follows from IH~11 and Proposition~\ref{prop:719} by the argument of \cite[Proposition~7.26]{art}, and the passage from all ranks to $B(m,n)$ is Section~8 of ART; both are discussed in Section~\ref{sec:step}.
\smallskip

The implication from Theorems~A, B and~C at every stage to the infinitude of $B(m,n)$ is the form in which the reduction is formalized (Section~\ref{sec:formal}).
Sections~\ref{sec:splice}--\ref{sec:low} outline the proofs of Theorems~A, B and~C.

\section{The splice}\label{sec:splice}
This section concerns Theorem~A. We keep the stage $r\ge2$.
By IH~11 for rank $r-1$ the word $Y=L_1H^NR_2$ is in $\Can_{r-1}$, and $Y\in\SCan_{\lambda,r}$ (cf.~\cite[Lemma~7.17]{art}), because a long occurrence of $Y$ has fewer than $2|H|$ letters in common with $H^N$ and is therefore a subword of $L_1H^\tau R_1$ or of $L_2H^\tau R_2$, which are $\lambda$-bounded. Hence $\can_r(Y)$ is the result of the decision process on $Y$, and one has to show that the decision process turns no long occurrence of $Y$.
The words $W_1=L_1H^\tau R_1$ and $W_2=L_2H^\tau R_2$ are canonical of rank $r$, so the decision process turns nothing in them \cite[Lemma~4.24]{full}.
The word $Y$ has the prefix $L_1H^\tau$ in common with $W_1$ and the suffix $H^\tau R_2$ in common with $W_2$, and every subword $H^k$ of $Y$ with $k\le\tau$ occurs in $W_1$ and in $W_2$.
The task is therefore to show that the decision for a long occurrence of $Y$ depends only on a part of $Y$ which is also a part of $W_1$ or of $W_2$.

ART achieve this with \cite[Corollaries~7.12, 7.13]{art}: six or seven periods to the right of $u$ are a right context for $u$, likewise on the left, so that the decision depends on at most thirteen periods; the argument uses $\tau\ge13$.
For $\tau=12$ the following sharper statement is used.

\begin{lemma}[Four-shift lemma; \cite{full}, Lemma~11.8]\label{lem:fourshift}
Let $W=\mathrm{Pre}\,X^N\mathrm{Post}\in\SCan_{\lambda,r}$, where $X$ is primitive and $X^n\notin\Rel_r$, and let $u$ be a long occurrence of $W$ with starting position $p$ such that
\[
 |\mathrm{Pre}|<p\qquad\text{and}\qquad p+|u|+5|X|\le|\mathrm{Pre}|+N|X| .
\]
Then the last member of every certification or un-certification sequence in $W$ to the right of $u$ has starting position less than $p+4|X|$.
\end{lemma}
\idea The periodic shifts of $u$ by $|X|,2|X|,3|X|,4|X|$ are long occurrences of $W$, and all long occurrences between $u$ and its fourth shift repeat with period $|X|$.
A sequence which starts at $u$ and reaches the fourth shift therefore consists of blocks of members which are periodic shifts of each other.
As in \cite[Lemma~7.4, Remark~7.5]{art}, such members have equal measures in the witness, and Conditions~(2) and~(4) of the definition then force equal values of the sequence $m$ at the corresponding indices.
The sequence $m$ has no block $BBb$, and this bounds the number of periods.
The precise count \cite[Lemmas~6.3--6.14]{full} shows that a sequence whose first member begins at or before $p$ cannot reach $p+4|X|$; it needs $36\tau+16\le n$ and a separate treatment of the first member, which is the only one whose left neighbour is not a periodic shift.
The bound of four periods, where \cite[Lemma~7.10]{art} has five or six, comes from a finer analysis of the first members and from properties of the particular sequence $m$ of Section~\ref{sec:art}: it is the Thue--Morse sequence \cite{thue} shifted by two places, written with the values $1$ and $2$; it has no block $BBb$, no three consecutive values of it are equal, and $m(i)=m(i+1)$ only for odd $i$.
\smallskip

It follows that four periods to the right of $u$ form a right context for $u$, and by inverses four periods to the left form a left context \cite[Lemma~11.9]{full}.
If two words of $\SCan_{\lambda,r}$ have a common subword containing a long occurrence $u$ together with its fourth shift to the right, inside a power with five further periods in the first word, and with its fourth shift to the left, inside a power with five further periods in the second word, then $u$ is turned in the first word if and only if it is turned in the second \cite[Lemma~11.10]{full}.

\smallskip
\noindent\emph{Outline of the proof of Theorem~A} \cite[Lemma~11.11]{full}.
Let $u$ be a long occurrence of $Y=L_1H^NR_2$.
Three cases are distinguished according to the position of $u$ relative to the power $H^N$.
If $u$ begins in $L_1$ or within the first periods of $H^N$, then $u$ and a right context for it lie in the common prefix $L_1H^\tau$ of $Y$ and $W_1$: here the right context is obtained from the forms of \cite[Lemma~7.10, Corollary~7.12]{art} proved in \cite[Lemmas~11.32--11.37]{full}, which need seven periods and one more on the left, and twelve are available.
All sequences to the left of $u$ are the same in both words.
Hence $u$ has the same decision in $Y$ and in $W_1$, and is not turned.
The case that $u$ lies near the right end is symmetric, with $W_2$.
In the remaining case $u$ lies inside $H^N$ with at least five periods on each side.
By the four-shift lemma its decision depends only on a subword $H^{k'}$ containing $u$ and four shifts on each side, where $9\le k'\le11$ depending on $|u|$ and on the starting position of $u$ modulo $|H|$.
Since $1+k'\le12=\tau$, this subword occurs in $H^\tau$ inside $W_1$ at a starting position which is congruent modulo $|H|$, and the comparison of the two words stated before the outline shows that $u$ is not turned.
The number of periods available is exactly sufficient: $k'=11$ occurs.

\section{Windows which contain a long occurrence properly}\label{sec:high}
In this section we consider product data or prefix data with $C\ne Z$ and a window $V^\tau$, with starting position $q$, such that $V$ has a marked cyclic shift $V_0=wG$, $w=a^ma_0$.
Theorem~B is a consequence of the following theorem; the formal proof of Theorem~B also proceeds in this way.
The terms \emph{shift class}, \emph{seam-turned product}, \emph{new}, \emph{long preimage}, \emph{certification segment} and \emph{middle range} introduced in this section do not occur in ART.

\begin{theorem}[\cite{full}, Theorem~6.23]\label{thm:nohigh}
No long occurrence of $C$ is properly contained in the window.
\end{theorem}

We describe the steps of the proof. Suppose that a long occurrence $u$ of $C$, with root $b$, is properly contained in the window.

\begin{lemma}[\cite{full}, Lemma~6.1]\label{lem:length}
A fractional power of rank $r$ which is a subword of a power of $V$ has length less than $2|V|$.
\end{lemma}
\idea Let its root be $c$. If it had length $\ge2|V|$, it would contain $a^\tau$, and a root of rank $r$ does not cyclically contain the $\tau$-th power of another one \cite[Corollary~4.6]{art}, so $|c|<\tau|a|\le|V|$. The word then has the periods $|V|$ and $|c|$ and length at least their sum, and the theorem of Fine and Wilf \cite{fw} contradicts the primitivity of $V$.
\smallskip

\emph{The periodic shifts.}
Let $g_0,\dots,g_{k_0-1}$ be all periodic shifts of $u$ which are properly contained in the window, enumerated from left to right, with starting positions $p_0+j|V|$; they are long occurrences of $C$.
Since $|u|<2|V|$ and $q<p_0\le q+|V|$, one has $k_0\ge\tau-2=10$; more precisely $k_0\in\{10,11\}$ if $|u|\ge|V|$ and $k_0\in\{11,12\}$ if $|u|<|V|$ \cite[Lemma~6.19]{full}.
Two long occurrences properly contained in the window are in the same \emph{shift class} if one is a periodic shift of the other; let $k\ge1$ be the number of shift classes, that is, the number of properly contained long occurrences beginning in $[p_0,p_0+|V|)$.
If $|u|\ge|V|$ then $k=1$ \cite[Lemma~6.20]{full}.

\begin{lemma}[Seam-turned product; cf.~\cite{art}, Lemma~4.70; \cite{full}, Lemma~5.7]\label{lem:seamprod}
Let $\eta$ satisfy $9\tau+5\le\eta$ and $2\eta+14\tau+2\le n$.
For product data and for prefix data there is a word
\[
 C_1=A_1QB_1\in\SCan_{n-\eta,r}
\]
with $A_1$ a prefix of $A''$ and $B_1$ a suffix of $B''$, such that $C$ is the result of the decision process on $C_1$, and one of the following holds.
\begin{enumerate}
\item $Z\in\SCan_{n-\eta,r}$ and $C_1=Z$, $A_1=A''$, $Q=E$, $B_1=B''$ (no seam turn is performed).
\item $Z\notin\SCan_{n-\eta,r}$, the data are product data, $C_1$ is obtained from $Z$ by a sequence of seam turns as in \cite[Lemma~4.70]{art}, in the form of \cite[Lemmas~5.3, 5.4]{full}, and $Q=T_1T_2\rho T_3$, where $T_1,T_2,T_3$ are subwords of sides of canonical triangles of rank $r-1$, $T_2=1$ or $T_3=1$, and $\rho$ is a fractional power of rank $r$.
\end{enumerate}
\end{lemma}
We call $C_1$ the \emph{seam-turned product}.
In this section it is used with $\eta=11\tau+6$ $(=138)$, in Section~\ref{sec:low} with $\eta=11\tau+5$ $(=137)$.
The value $138$ is chosen here because the remainder of a turned occurrence of $C_1$ then has more than $138-2\tau-2\varepsilon=64$ periods left after its two sides and the changes caused by its two neighbours, which is above $5\tau+3$.

\emph{The three kinds of long occurrences of $C$.}
The long occurrences of $C_1$ which are turned by the decision process form a stable sequence.
For a long occurrence $g$ of $C$ let $e(g)$ be the sum, over the neighbours of $g$ among the long occurrences of $C$ which are results of turns, of $\tau+1$ if the neighbour has a root of the same length as $g$ and of $\varepsilon=2\tau+1$ otherwise.
Then exactly one of the following holds \cite[Lemma~6.18]{full}.
\begin{itemize}
\item[(T)] $g$ is the occurrence $\widehat v$ of a turn performed by the decision process; then $\Lambda_r(g)>9\tau+6-e(g)$ $(=114-e(g))$.
\item[(N)] $g$ is not of this kind and the occurrence of $C_1$ corresponding to $g$ has $\Lambda_r$-measure $<5\tau+3$; then $g$ has a neighbour of kind (T) and $\Lambda_r(g)<5\tau+3+e(g)$. We call $g$ \emph{new}.
\item[(U)] Otherwise the occurrence of $C_1$ corresponding to $g$ is a long occurrence of $C_1$ which is not turned; we say that $g$ \emph{has a long preimage}.
\end{itemize}
The bound in (T) holds because the turned occurrence of $C_1$ has $\Lambda_r$-measure at most $n-(11\tau+6)$.
At most three long occurrences of $C_1$ are neither contained in $A_1$ and end before its end, nor contained in $B_1$ and begin after its beginning \cite[Lemma~6.17]{full}: at most one such occurrence has $\tau+1$ periods in $A_1$, at most one has $\tau+1$ periods in $B_1$, and any other has fewer than $\tau$ periods in each of at most two subwords of sides and therefore more than $\tau+1$ periods in $\rho$, which again determines it.

\emph{Certification segments.}
If no occurrence of $C_1$ is turned, then $C=C_1$ and every long occurrence in the middle is one of the at most three just described, against $k_0\ge10$.
Let $x_0$ be the left-most turned occurrence of $C_1$ and suppose that it is contained in $A_1$ and ends before the end of $A_1$.
Let $x_0,x_1,\dots,x_{k_1}$ be the long occurrences of $C_1$ from $x_0$ up to the last one with this property.
The \emph{left certification segment} $\mathcal Z_L$ is the set of occurrences of $C$ corresponding to $x_0,\dots,x_{k_1}$, where the last one is omitted if its corresponding occurrence is not long; if $x_0$ does not have the property, $\mathcal Z_L=\emptyset$.
The \emph{right certification segment} $\mathcal Z_R$ is defined by inverses, and the \emph{middle range} consists of the long occurrences of $C$ in $M_3$ strictly between the two segments.

\begin{lemma}[\cite{full}, Lemma~6.21]\label{lem:segments}
The members of $\mathcal Z_L$ are consecutive long occurrences of $C$ and, if there are at least two of them, they are the first members of a certification or un-certification sequence in $C$ to the right of the first.
Every long occurrence of $C$ in the middle belongs to $\mathcal Z_L$, to $\mathcal Z_R$ or to the middle range, and at most three members of the middle range are of kind \textup{(T)} or \textup{(U)}.
\end{lemma}
\idea The word $C_1$ and the canonical word $A$ have the common prefix $A_1$.
The occurrence $x_0$ is turned in $C_1$ and is not turned in $A$.
The two decisions can differ only if some certification or un-certification sequence to the right of $x_0$ is different in the two words, and by \cite[Lemma~5.10]{art} this is possible only if such a sequence reaches the end of the common prefix.
Hence a sequence to the right of $x_0$ in $C_1$ contains $x_1,\dots,x_{k_1}$; it is carried from $C_1$ to $C$ by following the turns \cite[Lemmas~6.15, 6.16]{full}.
The last assertion holds because an occurrence of kind (T) or (U) in the middle range comes from one of the at most three long occurrences of $C_1$ at the seam.
\smallskip

\begin{lemma}[cf.~\cite{art}, Lemma~7.10, Corollary~7.11; \cite{full}, Lemmas~6.4, 6.24 and \S6.6]\label{lem:coverbound}
A certification segment contains at most four of the periodic shifts $g_j$.
If it contains four, then $k=1$ and the four shifts are consecutive members $y_{j+1},\dots,y_{j+4}$ of a certification or un-certification sequence $(y_0,y_1,\dots)$ in $C$, with $j$ odd, $m(j+2)=m(j+3)$, and $y_j$ beginning at or before $q$.
\end{lemma}
This is the count behind the four-shift lemma of Section~\ref{sec:splice}, applied to the sequence of Lemma~\ref{lem:segments}.

\begin{lemma}[\cite{full}, Lemma~6.22]\label{lem:four}
Let $W=\mathrm{Pre}\,V_1^N\mathrm{Post}\in\SCan_{\lambda,r}$ with $V_1$ primitive, $V_1^n\notin\Rel_r$, and $q_1=|\mathrm{Pre}|$.
Suppose that a certification or un-certification sequence in $W$ contains four consecutive members $y_{j+1},\dots,y_{j+4}$ which are occurrences of one word $u$, with root $b$ of rank $r$, at the starting positions $p_0+i|V_1|$, $0\le i\le3$, where $q_1<p_0\le q_1+|V_1|$, the fourth ends before $q_1+N|V_1|$, and $|u|<2|V_1|$.
Suppose that $y_j$ begins at or before $q_1$, that $j$ is odd and that $m(j+2)=m(j+3)$. Then
\[
 |u|>(8\tau+4)|b|\ (=100|b|)\qquad\text{and}\qquad p_0-q_1<\max(|V_1|-|u|,0)+(4\tau+1)|b|\ (=49|b|).
\]
\end{lemma}
\idea In the witness the measure of a member is the sum of a term depending on its own side and of two terms depending on the sides of its left and right neighbours.
For the four periodic shifts the right terms of the first three and the left terms of the last three coincide.
Conditions~(2) and~(4) then show that all four are turned in the witness and that the measures $W_0,W_1,W_2$ of the first three satisfy $W_i\le\lambda_{m(\cdot)}<W_i+\delta$, where $\delta<12.5$ is the effect of the right neighbour.
The three values of $m$ are not all equal, so two of the measures differ by more than $\lambda_1-\lambda_2-\delta>13$, although $W_1=W_2$; the difference must come from the left term of the first shift, whose left neighbour $y_j$ is not a periodic shift.
If the part of the window before the first shift contained $4\tau+1$ periods of the preceding shift of $u$, the left neighbour would be contained in the maximal fractional power of $b$ containing that shift, or would be isolated from $y_{j+1}$, and the left term would differ from the periodic one by less than $13$.
The first inequality follows from the same comparison: if $\Lambda_r(u)\le8\tau+4$, the turned occurrences are so long that all three indices have $m=1$.
\smallskip

\noindent\emph{Outline of the proof of Theorem~\ref{thm:nohigh}} \cite[\S6.6]{full}.
\emph{Case $k=1$.} The properly contained long occurrences are exactly $g_0,\dots,g_{k_0-1}$.
An inner shift $g_j$, $0<j<k_0-1$, is not new: by (N) a new one would have $\Lambda_r(u)<5\tau+3+2(\tau+1)=89$, while its neighbour of kind (T), a periodic shift of the same word, would have $\Lambda_r(u)>9\tau+6-\varepsilon=89$ by (T).
Hence each inner shift lies in a certification segment or is one of at most three members of the middle range, and with $z_L,z_R$ the numbers of shifts in the two segments
\[
 k_0-2\le\max(z_L-1,0)+3+\max(z_R-1,0)\le 9 .
\]
So $k_0\le11$, and $k_0\ge10$ forces a segment with four shifts.
Lemmas~\ref{lem:coverbound} and~\ref{lem:four} then give $|u|>100|b|$ and $c_L<49|b|$ for the number $c_L=p_0-q-\max(|V|-|u|,0)$ (or, by inverses, the corresponding inequality $c_R<49|b|$ at the right end of the window).
On the other hand the number $k_0$ determines how the two ends of the window are placed relative to the shifts \cite[Lemma~6.19]{full}.
For $k_0=11$ both segments contain four shifts; if $|u|\ge|V|$, then $c_L+c_R=2|V|-|u|>98|b|$, because two consecutive shifts have fewer than $|b|$ letters in common, and if $|u|<|V|$, then $\max(c_L,c_R)\ge|u|/2>50|b|$.
For $k_0=10$ (and then $|u|\ge|V|$) both $c_L$ and $c_R$ are at least $2|V|-|u|>98|b|$.
Each of these contradicts the bound $49|b|$.

\emph{Case $k\ge2$.} Then $|u|<|V|$ and $k_0\ge11$.
A segment contains at most three shifts of $u$, since four force $k=1$.
The middle range contains at most four shifts of $u$: it has no three consecutive new members, at most three members which are not new, and for $k=2$ the comparison of (T) and (N) for a turned member and a new periodic shift of it excludes five \cite[Lemma~6.25]{full}.
Hence $k_0\le3+4+3=10$, a contradiction.
For prefix data the right segment is empty and the same counts apply.
\smallskip

Theorem~\ref{thm:nohigh} implies Theorem~B: in the situation of Theorem~B with $M\ge1$ the occurrence at $p$ would be a long occurrence properly contained in the window.

\section{Windows which contain no long occurrence properly}\label{sec:low}
This section concerns Theorem~C in the form of Lemma~\ref{lem:count87}.
Throughout, product data or prefix data with $C\ne Z$ are given, together with a window $V^\tau$ with starting position $q$ and a marked cyclic shift $V_0=wG$, $w=a^ma_0$, such that the window contains no long occurrence properly and such that $m\ge\tau+1$ or $V$ is cyclically $(\tau+1)$-free of rank $r$ (and then $m=\tau$).
We have to derive a contradiction.
Let $\nu\in\{\tau-1,\tau\}$ be the number of marked occurrences contained in the window.
The proof counts them: the window is covered by a bounded number of pieces, each of which can contain only few marked occurrences, and the pieces together cannot contain eleven.
The terms \emph{cover}, \emph{piece}, \emph{copied interval}, \emph{bounding occurrence}, \emph{remainder piece}, \emph{inherited segment}, \emph{complete}, \emph{truncated}, \emph{inner} and \emph{outer end}, \emph{enters}, \emph{capacity}, \emph{rigid} and \emph{closed} introduced in this section do not occur in ART.

\subsection{Pieces and the counting inequality}
\begin{lemma}[\cite{full}, \S7.3 and \S10.1]\label{lem:nolongpower}
No subword of a power of $V$ is a fractional power of rank $r$ of $\Lambda_r$-measure $\ge5\tau+3$.
If $V$ is cyclically $(\tau+1)$-free of rank $r$, every fractional power of rank $r$ which is a subword of a power of $V$ has $\Lambda_r$-measure $<\tau+2$ $(=14)$.
\end{lemma}
\idea Such a subword has length less than $2|V|$ (Lemma~\ref{lem:length}); the maximal fractional power containing it inside the periodic word can be shifted by a multiple of $|V|$ so that it and the two letters next to it lie properly inside the window, where it would be a long occurrence of $C$.
For the second assertion, a root $c$ with $(\tau+1)|c|\le|V|$ would give $c^{\tau+1}$ in a cyclic shift of $V$, and otherwise the theorem of Fine and Wilf bounds the length by $|V|+|c|<(\tau+2)|c|$.
\smallskip

A \emph{cover} of the window is a factorization of the occurrence $V^\tau$ into consecutive, possibly empty subwords, its \emph{pieces}.
A piece is \emph{periodic} if it is a fractional power of rank $r$, and \emph{free} if it is $\tau$-free of rank $r$.
Subwords of sides of canonical triangles of rank $r-1$ are free.

\begin{lemma}[\cite{full}, Lemmas~7.1--7.5]\label{lem:pieces}
\begin{enumerate}
\item A periodic piece contains at most one marked occurrence. If $m\ge\tau+1$, $G\ne1$ and it contains one, it is equal to it.
\item If a periodic piece contains a marked occurrence, the word $G$ following it and the first $\iota$ letters of the next marked occurrence, then $\iota\le|a|+|a_0|$; the same holds on the left.
\item A free piece contains no marked occurrence.
\item (Counting inequality.) If the window is covered by $k$ pieces, of which $\pi$ are periodic pieces containing a marked occurrence, and if $\omega$ marked occurrences are contained in pieces which are neither periodic nor free, then
\[
 \nu\le(k-1)+\pi+\omega .
\]
\item (End correction.) If $\nu=\tau-1$ and the first and the last piece are periodic, they do not both contain a marked occurrence.
\end{enumerate}
\end{lemma}
\idea (1) and (2) are statements about two periodic words, with periods $|V|$ and $|c|$ for the root $c$ of the piece, which agree on a long interval; they follow from the theorem of Fine and Wilf, from the fact that $c$ does not cyclically contain $a^\tau$, and, in (2), from the two letters which prevent $w$ from being prolonged in $GwG$. Part (2) requires a case distinction on $|c|$ modulo $|a|$ and is the only part which is not immediate.
(3) holds because $w$ contains $a^\tau$.
(4): a marked occurrence which is not contained in a piece contains one of the $k-1$ boundaries in its interior, and different marked occurrences are disjoint.
(5): if $\nu=\tau-1$, the window begins with a proper suffix and ends with a proper prefix of an occurrence of $w$, of total length $|w|$; by (2) each of the two terminal pieces would cover at most $|a|+|a_0|$ of these letters, and $2(|a|+|a_0|)<\tau|a|+|a_0|\le|w|$.
\smallskip

The cover which we use comes from the seam-turned product $C_1=A_1QB_1\in\SCan_{n-(11\tau+5),r}$ of Lemma~\ref{lem:seamprod} with $\eta=11\tau+5$.
The decision process on $C_1$ turns the occurrences of a stable sequence, and its result $C$ can be computed by turning them from left to right.
Between two consecutive turns a part of $C_1$ is not changed.

\begin{lemma}[Copied interval; \cite{full}, Lemma~5.12]\label{lem:copied}
There are positions $s_0\le s_3$ in $C$, positions $p_1\le p_2$ in $C_1$ and subwords $S_0,S_1$ of sides of canonical triangles of rank $r-1$ such that
\[
 C[s_0,s_3)=S_0\;C_1[p_1,p_2)\;S_1,\qquad s_0\le q+2|V|,\qquad q+\tau|V|\le s_3+2|V| ,
\]
and such that the following holds.
\begin{enumerate}
\item If $q<s_0$, then $C[q,s_0)$ is a fractional power of rank $r$; if $s_3<q+\tau|V|$, then $C[s_3,q+\tau|V|)$ is a fractional power of rank $r$.
\item If $p_1<p_2$ and $p_1<|A_1|$, there is a long occurrence $u$ of $C_1$ which is turned by the decision process, with $C_1=P'uE_u\,C_1[p_1,|C_1|)$, where $E_u$ is a side of a canonical triangle of rank $r-1$ (the side called $E_2$ in the description of the turn of $u$ in Section~\ref{sec:art}).
\item If $p_2>|A_1Q|$ and $p_1<p_2$, there is a long occurrence $u'$ of $C_1$ which is turned by the decision process, such that either $u'$ begins at or after $p_2$ and the subword of $C_1$ between $p_2$ and $u'$ is a subword of such a side, or $p_2$ lies in $u'$ and the part of $C_1[p_1,p_2)$ in $u'$ is a fractional power of rank $r$.
\end{enumerate}
\end{lemma}
We call $C_1[p_1,p_2)$ the \emph{copied interval}, $u$ and $u'$ its left and right \emph{bounding occurrences}, and the words in (1) the left and right \emph{remainder pieces}; they are parts of the remainders of the turns of $u$ and $u'$.
\smallskip

\idea Among the intervals of $C_1$ which survive between consecutive turns, one covers all but at most two periods at each end of the window: the image of a turned occurrence in $C$ consists of two subwords of sides and a remainder $v'$, which is a fractional power of rank $r$; by Lemma~\ref{lem:nolongpower} and since the window contains no long occurrence properly, such a remainder can cover part of the window only at its two ends, and by Lemma~\ref{lem:length} it covers less than two periods there.
The technical work is to follow the positions through the successive turns.
\smallskip

The part of the copied interval in $A_1$, restricted to the window, is the \emph{left inherited segment} $I_L$; the part in $B_1$ gives the \emph{right inherited segment} $I_R$.
An inherited segment is \emph{complete} if the window contains the image of the corresponding end $p_1$ (respectively $p_2$) of the copied interval, and \emph{truncated} if the window begins (respectively ends) strictly inside the segment; in the latter case the remainder piece and the word $S_0$ (respectively $S_1$) on that side are outside the window.
The end of an inherited segment towards $Q$ is its \emph{inner} end and the other one its \emph{outer} end.
We say that a long occurrence (of $C_1$, of $A$ or of $B$) \emph{enters} the segment at one of its ends if it has a common part with the segment, is not contained in it, and contains the letter of the segment at that end.
Let $e\in\{0,1,2\}$ be the number of truncated inherited segments.
By Lemmas~\ref{lem:seamprod} and~\ref{lem:copied} the window has the cover
\begin{equation}\label{eq:cover}
 F_L\ \,S_0\ \,I_L\ \,[\,Q\,]\ \,I_R\ \,S_1\ \,F_R ,
\end{equation}
where $F_L,F_R$ are the remainder pieces, which are periodic; $S_0,S_1$ are free; and $[Q]$ stands for the free piece $E$ if no seam turn was performed, and for at most two free pieces and one periodic piece otherwise.
Any of the pieces may be empty or lie outside the window.
Only the inherited segments are neither periodic nor free.
Let $\omega$ be the number of marked occurrences contained in $I_L$ or in $I_R$.
Lemma~\ref{lem:pieces}(4),(5) gives lower bounds for $\omega$, listed in Table~\ref{tab:required}; for instance, without seam turns and with both remainder pieces there are at most $7$ pieces, hence $6$ boundaries, and $2$ periodic pieces which contain together at most one marked occurrence if $\nu=11$, so that $\omega\ge11-6-1=4$.
\begin{table}[ht]
\centering\small
\begin{tabular}{llccc}\toprule
Seam turns & Remainder pieces & Boundaries & Periodic pieces & $\omega$ at least \\ \midrule
performed & $2$ & $8$ & $3$ & $1$\\
performed & $1$ & $7$ & $2$ & $2+e$\\
performed & $0$ & $6$ & $1$ & $4+e$\\
none & $2$ & $6$ & $2$ & $4$\\
none & $1$ & $5$ & $1$ & $5+e$\\
none & $0$ & $4$ & $0$ & $7+e$\\ \bottomrule
\end{tabular}
\caption{The number of marked occurrences which the inherited segments must contain. The third and fourth columns give the maximal numbers for the cover \eqref{eq:cover}; a truncated inherited segment removes one more boundary.}\label{tab:required}
\end{table}

\subsection{Transfer of decisions and the capacity of an inherited segment}
The upper bounds for $\omega$ all come from one observation.
Let $I_L$ be non-empty and let $u$ be the left bounding occurrence.
Since $A_1$ is a prefix of $A''$, the occurrence $u$ and the letter following it lie in the common prefix of $C_1$ and of the canonical word $A$ (for prefix data: of the word of $\Can_r$ of which $A_1$ is a prefix).
Hence $u$ is a long occurrence of $A$ as well.
It is turned by the decision process in $C_1$, and it is not turned in $A$, because $A\in\Can_r$.
\emph{So the decision for $u$ is different in the two words, although the words agree up to the inner end of the inherited segment.}
The following lemma says when this is impossible.
In it $X$ stands for $C_1$ and $A$ for the canonical word; by inverses it applies to the right inherited segment and $B$.

\begin{lemma}[Transfer of a decision]\label{lem:transfer}
Let $X\in\SCan_{n-(11\tau+5),r}$ and $A\in\Can_r$ have a common prefix, and let $u$ be a long occurrence of both words inside this prefix. In each of the following cases $u$ is turned by the decision process in $X$ if and only if it is turned in $A$.
\begin{enumerate}
\item \textup{(\cite{full}, Lemma~9.14.)} The common prefix contains, to the right of $u$, two disjoint $\tau$-th powers of rank $r$ such that every long occurrence of $X$ and every long occurrence of $A$ either ends before the first of the two powers begins or begins after the second one ends.
\item \textup{(\cite{full}, Lemma~9.7.)} The common prefix ends with a subword $X[x,e)$ of a power of $V$ which contains $\nu'$ consecutive marked occurrences, $u$ begins at or before $x$, no long occurrence of $X$ begins after $x$ and ends before $e$, and either $V$ is cyclically $(\tau+1)$-free of rank $r$ and $\nu'\ge7$, or $m\ge\tau+1$ and $\nu'\ge5$.
\end{enumerate}
\end{lemma}
\idea In (1), let $z$ be the last long occurrence which ends before the two powers; it is the same in both words, and so are all long occurrences up to $z$ and the letters next to them.
A long occurrence which begins after the two powers is isolated from $z$, and with two powers between them no turn on one side changes the text on the other side, in either word \cite[Lemmas~9.4--9.6]{full}; this uses $4\tau+\tau+2\le5\tau+3$.
Therefore no certification or un-certification sequence contains occurrences on both sides (cf.~\cite[Lemma~5.10]{art}), the sequences to the right of $u$, their witnesses and the measures in them coincide in $X$ and $A$, and so do the winner sides.
The care needed is in the comparison of the two words after turns: the results of the turns are compared through the canonical triangles, using IH~11 for rank $r-1$ at the $\tau$-th powers.
(2) is reduced to the same situation: the last long occurrence beginning at or before $x$ and the first one after it are periodic pieces on the power of $V$, each of them has a common part with at most two of the marked occurrences by Lemma~\ref{lem:pieces}, and the remaining marked occurrences supply the $\tau$-th powers.
\smallskip

\begin{corollary}[Capacities; \cite{full}, \S10.1]\label{cor:capacity}
Let $r\ge3$ and let $V$ be cyclically $(\tau+1)$-free of rank $r$.
A complete inherited segment contains at most three marked occurrences, and a truncated one at most five.
\end{corollary}
\idea A long occurrence of $C_1$ or of $A$ which has a common part with the inherited segment is not contained in it (Lemma~\ref{lem:nolongpower}); it enters at one of its two ends, and its part in the segment is a periodic piece, which has a common part with at most two marked occurrences.
At the outer end of a complete segment no long occurrence enters: by Lemma~\ref{lem:copied}(2) the segment is preceded by the side $E_u$ and by $u$, and an entering occurrence would have less than $\tau+1$ periods in common with $u$, less than $\tau$ in $E_u$ and less than $\tau+2$ in the segment, in all less than $39<5\tau+3$.
Hence among four marked occurrences of a complete segment, or six of a truncated one, two have no common part with any long occurrence, and Lemma~\ref{lem:transfer}(1) contradicts the fact that the decision for $u$ has changed.
\smallskip

We call the largest number of marked occurrences which an inherited segment can contain, under the hypotheses of the case considered, its \emph{capacity}.
The general capacities $3$ and $5$ are not sufficient for Table~\ref{tab:required}: with both segments present they allow $\omega=6$ to $10$.
The remaining work consists in showing that the inner end of an inherited segment is entered by a long occurrence only in special situations; if no long occurrence enters there, the capacity drops to $1$ for a complete and to $3$ for a truncated segment.

\subsection{The nine cases}
The hypotheses of this section are divided as follows.
\begin{center}\small
\begin{tabular}{rl}\toprule
Case & Hypothesis \\ \midrule
1 & prefix data (any $r\ge2$, any marked cyclic shift)\\
2 & product data, $r=2$\\
3 & product data, $r\ge3$, $m\ge\tau+1$\\
4 & product data, $r\ge3$, $m=\tau$, no seam turn, no remainder piece\\
5 & product data, $r\ge3$, $m=\tau$, no seam turn, one remainder piece\\
6 & product data, $r\ge3$, $m=\tau$, no seam turn, two remainder pieces\\
7 & product data, $r\ge3$, $m=\tau$, seam turns performed, no remainder piece\\
8 & product data, $r\ge3$, $m=\tau$, seam turns performed, one remainder piece\\
9 & product data, $r\ge3$, $m=\tau$, seam turns performed, two remainder pieces\\ \bottomrule
\end{tabular}
\end{center}
In Cases~4--9, $V$ is cyclically $(\tau+1)$-free of rank $r$.
``No seam turn'' means $Z\in\SCan_{n-(11\tau+5),r}$, alternative (1) of Lemma~\ref{lem:seamprod}; the left remainder piece is present if $q<s_0$ and the right one if $s_3<q+\tau|V|$.
The division is exhaustive: the data are prefix data or product data; for product data $r=2$ or $r\ge3$; for $r\ge3$ the standing hypothesis says that $m\ge\tau+1$ or that $V$ is cyclically $(\tau+1)$-free of rank $r$ with $m=\tau$; and in the latter case the two alternatives of Lemma~\ref{lem:seamprod} and the two tests $q<s_0$, $s_3<q+\tau|V|$ give the six Cases~4--9.
No assumption is made that the pieces are non-empty, so that degenerate positions of the window (for instance a window inside one piece, or a seam occurrence which has disappeared completely) are included.

\begin{proposition}[\cite{full}, Proposition~10.13]\label{prop:nine}
Each of the Cases~1--9 is impossible. Consequently Theorem~C holds.
\end{proposition}
We now describe the nine arguments.

\subsubsection*{Case 1: prefix data}
\emph{Reference:} \cite[\S7.4]{full}.
Here $B''=1$, and $Z=A''E$ is $(\frac n2+4\tau+1)$-bounded of rank $r$, because $A''$ is $\lambda$-bounded and $E$ is $\tau$-free; hence no seam turn is performed, $C_1=Z$, there is no right inherited segment, and the cover is $F_L\,S_0\,I_L\,E\,S_1\,F_R$.
By Lemma~\ref{lem:pieces} the segment $I_L$ must contain at least $5$ marked occurrences if both remainder pieces are present, at least $6$ if one is present and at least $8$ if none is; if $I_L$ is truncated, $F_L$ and $S_0$ are absent and it must contain at least $7$.
On the other hand, Lemma~\ref{lem:transfer}(2) with the common prefix ending at the end of the last marked occurrence of $I_L$ shows that $I_L$ contains at most $6$ marked occurrences if $m=\tau$ and at most $4$ if $m\ge\tau+1$, and a complete $I_L$ contains at most $3$ if $m=\tau$: four marked occurrences which follow directly on the side $E_u$ of the bounding occurrence are excluded by a variant of the same argument \cite[Lemma~9.8]{full}.
In every combination the required number exceeds the capacity.
This case uses no property of rank $2$ or of the marking beyond those stated, and it is what yields IH~12.

\subsubsection*{Case 2: product data, $r=2$}
\emph{Reference:} \cite[\S8, Lemmas~8.1--8.7]{full}.
The canonical words of rank $1$ are the reduced words whose maximal powers of a letter have exponent at most $\frac{n-1}2$ in absolute value, and the sides of the canonical triangles of rank $1$ are powers of one letter.
A turn of rank $2$ therefore changes the neighbouring text by at most one such power at each end, and the decision process can be followed explicitly.
The analogue of the transfer principle is \cite[Lemma~8.5]{full}: to the right of an occurrence whose decision differs in $C_1$ and in $A$, the text up to the seam is covered by successive long occurrences and by powers of letters between them.
Consequently the inherited segments are themselves covered by periodic pieces and powers of letters, and the whole window is covered by at most $5$ periodic pieces and $9$ powers of a letter \cite[Lemma~8.6]{full}.
A power of a letter inside a marked occurrence has fewer than $|a|$ letters.
A marked occurrence which meets no periodic piece other than pieces containing a marked occurrence would be covered by the parts in it of the two neighbouring periodic pieces and by nine powers of letters, of total length at most $2(|a|+|a_0|)+9(|a|-1)<\tau|a|+|a_0|\le|w|$.
Hence every marked occurrence is contained in a periodic piece or meets a periodic piece which contains none, and such a piece meets at most two.
With $\pi$ periodic pieces containing one, $\nu\le\pi+2(5-\pi)\le10$, against $\nu\ge11$ \cite[Lemma~8.7]{full}.
The difficulty lies in \cite[Lemma~8.6]{full}, which must locate all pieces at their actual positions after several turns.

\subsubsection*{Case 3: product data, $r\ge3$, $m\ge\tau+1$}
\emph{Reference:} \cite[\S9.3, \S9.4]{full}.
Suppose first that some fractional power of rank $r$, with root $c$, which is a subword of a power of $V$ has $\Lambda_r$-measure $\ge2\tau+2$ $(=26)$, and take it maximal.
Its periodic shifts cut the periodic word into intervals of length $|V|$, each beginning $(\tau+1)|c|$ letters after the beginning of a shift.
Such an interval is not periodic, since it contains $\tau+1$ periods of $c$ and the letter at which this periodicity ends, and it is not free.
An inherited segment cannot contain two consecutive intervals, by Lemma~\ref{lem:transfer}(1): the two shifts in them provide two $\tau$-th powers which have no common part with any long occurrence.
The window contains at least $11$ of these intervals; each of them is contained in an inherited segment or contains a boundary of the cover in its interior; there are at most $8$ boundaries and $2$ segments, hence at most $10$ intervals.

If all fractional powers of rank $r$ in powers of $V$ have $\Lambda_r$-measure $<2\tau+2$, there is a cyclic shift $V'$ of $V$ which contains a $\tau$-th power of rank $r$ and is not a fractional power of rank $r$; we call it \emph{rigid}.
(It begins one letter before the maximal fractional power of $a$ containing $w$.)
No periodic and no free piece contains an occurrence of $V'$.
The window contains at least $11$ consecutive occurrences of $V'$, and by Lemma~\ref{lem:transfer}(1) a complete inherited segment contains at most two of them and a truncated one at most three.
With $\beta$ boundaries this allows at most $\beta+4$ occurrences, which settles all covers with $\beta\le6$.
For $\beta=7,8$ seam turns were performed and each segment must contain an occurrence of $V'$.
Then the whole of $Q$ lies in the window, the last seam occurrence $w_1=xQ_wy$, with $x$ a suffix of a prefix of $A$ and $y$ a prefix of a suffix of $B$, satisfies $\min(|x|,|y|)>(\frac n2-135)|b|$ for its root $b$, and the maximal occurrence containing $x$ in $A$ is a long occurrence which begins where $x$ begins.
A long occurrence of $A$ which enters $I_L$ at its inner end would have to pass through it, which the bound on common parts forbids; so the inner ends are not entered, the capacities drop by one, and at most $\beta+2\le10$ occurrences of $V'$ fit.
This argument applies when the last seam turn is of Type~1 or~2; for Types~3 and~4 a long occurrence may enter one of the two inner ends, but then $Q$ has fewer pieces, and the count again gives at most $10$.

\subsubsection*{Cases 4 and 5: no seam turn, at most one remainder piece}
\emph{Reference:} \cite[\S10.1]{full}.
Here $C_1=Z=A''EB''$, and Table~\ref{tab:required} requires $\omega\ge7+e$, respectively $\omega\ge5+e$.
We show $\omega\le4+2e$.
If one of the segments contains fewer than two marked occurrences this follows from Corollary~\ref{cor:capacity}.
Otherwise, in $C_1$ a long occurrence beginning in $I_L$ cannot leave the copied interval to the right, since it would contain two marked occurrences of $I_R$; so the inner ends can only be entered by long occurrences of the canonical words $A=A''E_1X$ and $B=X^{-1}E_2B''$.
A long occurrence of $A$ which begins in $I_L$ and passes its inner end has less than $\tau+2$ periods in $I_L$ (Lemma~\ref{lem:nolongpower}) and less than $\tau$ in $E_1$, hence more than $5\tau+3-(\tau+2)-\tau=3\tau+1$ $(=37)$ periods at the beginning of $X$.
The same holds for a long occurrence of $B^{-1}=B''^{-1}E_2^{-1}X$ which begins in $I_R^{-1}$.
If both exist, they have more than $37$ periods in common at the beginning of $X$, so they are fractional powers of the same root with the same starting point in the root, and the letters preceding $X$ in $A$ and in $B^{-1}$ coincide.
This contradicts the maximality of the cancellation $X\cdot X^{-1}$.
Hence one of the two inner ends is not entered, the capacity of that segment is $1$ if it is complete and $3$ if it is truncated, and $\omega\le4+2e$.
This is less than the required number except for one remainder piece and $e=1$, where $6=6$.
In that case equality would need $\nu=11$, a marked occurrence in the remainder piece, and a marked occurrence in the periodic piece cut out at the truncated end by the long occurrence entering there; these are two terminal periodic pieces, and Lemma~\ref{lem:pieces}(5) excludes them.

\subsubsection*{Case 6: no seam turn, two remainder pieces}
\emph{Reference:} \cite[\S10.1--\S10.3, Lemmas~10.2--10.4]{full}.
Both segments are complete, and $\omega\ge4$ is required.
The argument of Cases~4 and~5 gives $\omega\le4$ and leaves exactly the distributions $(1,3)$ and $(3,1)$ of the marked occurrences on $I_L,I_R$.
They are excluded by a sharper bound: \emph{a complete inherited segment contains at most two marked occurrences.}
Its proof is a one-sided version of the transfer.
The turn of the bounding occurrence $u$ is of Type~2, and its side $E_u$ ends exactly where the segment begins \cite[Lemma~10.2]{full}.
If the segment contains three marked occurrences, the next long occurrence $h$ of $A$ to the right of $u$ cannot begin before the end of the first of them: it would have to end inside the segment, which is excluded by $(\tau+1)+\tau+(\tau+2)<5\tau+3$, or to contain the two others.
Hence one $\tau$-th power lies between $u$ and $h$ in $A$, while in $C_1$ the next long occurrence is isolated from $u$.
One $\tau$-th power is enough to carry the canonical triangle at the right end of the turn of $u$ from $C_1$ to $A$, by splicing at this power with IH~11 for rank $r-1$ \cite[Lemma~10.4, \S10.2]{full}; then turning $h$ in $A$ has no effect on $u$ \cite[Lemma~9.3]{full}, the two sides of $u$ have the same lengths in both words, and the complement wins in $A$ as it does in $C_1$, a contradiction.
The delicate point is the case of equal lengths, where the sets $\mathcal U,\mathcal V$ of the tie rule have to be compared in the two words.

\subsubsection*{Case 7: seam turns performed, no remainder piece}
\emph{Reference:} \cite[\S10.1]{full}.
Table~\ref{tab:required} requires $\omega\ge4+e$.
The argument depends on the type of the last seam turn, with seam occurrence $w_1=xQ_wy$ as in Case~3.
If the turn is of Type~1 or~2 and both segments are non-empty, they enclose $Q$, and a long occurrence of $A$ entering $I_L$ at the inner end would have less than $\tau+2$ periods in $I_L$, less than $\tau$ in the one side lost between $I_L$ and $x$, and less than $\tau+1$ in common with the long occurrence through $x$; since $39<5\tau+3$ there is none.
A long occurrence of $C_1$ beginning in $I_L$ would have to contain marked occurrences of $I_R$.
So the capacities are $1$ for a complete and $3$ for a truncated segment, with the refinements needed when a segment contains fewer than two marked occurrences, and $\omega$ is smaller than required in each of the cases $e=0,1,2$; for $e=2$ equality $6=6$ is excluded by the end correction.
If one segment is empty, the other must contain $5+e$ marked occurrences, against $3+2e$.
For Types~3 and~4 the text lost between $I_L$ and $x$ may be longer than one side.
It is then described by an auxiliary maximal cancellation $K$ between the two canonical triangles of the turn, and long occurrences of $A$ and of $B^{-1}$ entering both inner ends and containing a marked occurrence each would both run over the beginning of $K$ with more than $\tau$, respectively $2\tau$, periods; as in Cases~4 and~5 this contradicts the maximality of $K$.
This is the longest verification of the nine, because the root of an entering occurrence may have length $|a|$ or a length between $(\tau-1)|a|$ and $\tau|a|$, and the strict bound $(\tau+2)+2\tau+(2\tau+1)=63$ of Section~\ref{sec:param} occurs here.

\subsubsection*{Cases 8 and 9: seam turns performed, one or two remainder pieces}
\emph{Reference:} \cite[\S10.4--\S10.6, Lemmas~10.5--10.12]{full}.
Here Table~\ref{tab:required} requires only $\omega\ge2+e$, respectively $\omega\ge1$, when all pieces of $Q$ are present, so the capacities must be brought down to $0$.
Let $k_I\le2$ be the number of non-empty inherited segments and let $s\le2$ and $j\le1$ be the numbers of non-empty free and periodic pieces of $Q$ in the window.
If $e=1$, let $o=1$ if the longest part of the truncated segment which is covered by a long occurrence entering at its outer end contains a marked occurrence, and $o=0$ otherwise; put $\Omega=\omega-o$ if $e=1$ and $\Omega=\omega$ if $e=0$.
The count of Lemma~\ref{lem:pieces}, with the end correction, gives
\[
 \Omega\ \ge\ 7-k_I-s-2j,\qquad 8-k_I-s-2j,\qquad 9-k_I-s-2j
\]
for two remainder pieces, for one remainder piece and $e=0$, and for one remainder piece and $e=1$, respectively \cite[\S10.6]{full}.
For the upper bounds one first shows that the seam occurrence is long on both sides: since the pieces of $Q$ are subwords of the window, the remainder of the last seam turn has $\Lambda_r$-measure $<\tau+2$, hence $|w_1|>(n-38)|b|$ for a turn of Type~2 and $|w_1|>(n-24)|b|$ otherwise, and therefore $\min(|x|,|y|)>(\frac n2-123)|b|\ge101.5|b|$ \cite[\S10.5, Lemmas~10.11, 10.12]{full}.
Thus $A$ contains a long occurrence beginning at $x$ and $B$ one ending at $y$, and a long occurrence entering an inherited segment at its inner end cannot pass them.
In this situation we say that the inner end is \emph{closed}: for every long occurrence of $A$ which has a common part with a marked occurrence of the segment, the part of the occurrence which begins at the beginning of the segment (or at the beginning of the occurrence, if this is later) has $\Lambda_r$-measure $<5\tau+3$.
The bounds obtained for this part are the strict bound $(\tau+2)+\tau+(3\tau+1)=63$ and, when the last seam turn is of Type~4, $(\tau+2)+\tau+\tau+24.5=62.5$ \cite[Lemma~10.6, \S10.5]{full}; these are the bounds mentioned in Section~\ref{sec:param}.
At a closed end the one-sided transfer of Case~6 applies already to a single marked occurrence, and a complete segment with a closed inner end contains no marked occurrence, a truncated one at most $2+o$ \cite[\S10.4--\S10.6, Lemmas~10.5--10.10]{full}.
If the last seam turn is of Type~1 or~2, or of Type~3 or~4 with a non-empty part of the seam occurrence left, both inner ends are closed, the upper bounds for $\Omega$ in the three situations are $(0,0,2)$ and the required numbers are at least $(1,2,3)$.
For Type~3 with nothing left of the seam occurrence only one of the two inner ends is closed, $j=0$, the required numbers are $(3,4,5)$ and the upper bounds $(2,2,4)$; for Type~4, $s\le1$, the required numbers are $(4,5,6)$ and the upper bounds $(3,3,5)$, where the last unit is gained from the cancellation $K$ of Case~7.
If only one segment is non-empty the required numbers exceed the upper bounds in the same way.

The proof that a complete segment with a closed inner end contains no marked occurrence \cite[Lemmas~10.5--10.9]{full} considers the long occurrence $h$ of $A$ following the bounding occurrence.
If a marked occurrence ends before $h$ begins, one $\tau$-th power lies between the bounding occurrence and $h$, and the argument of Case~6 applies.
Otherwise, for each of the four choices of sides of the two neighbours of $h$ (the bounding occurrence and the next long occurrence), the $\Lambda_r$-measure of $h$ is less than $5\tau+3+2\varepsilon=113$; hence its complement, after the loss of fewer than $2\tau$ periods to the two sides, has $\Lambda_r$-measure greater than $n-(11\tau+5)=\lambda_1$, and the complement of $h$ is not certified.
So no certification sequence turns $h$, and the decision for the bounding occurrence is again the same in $C_1$ and in $A$, a contradiction.

\section{The induction step and infinitude}\label{sec:step}
We collect the pieces. Let $\tau=12$, $m\ge2$ and $n\ge449$ odd.

\begin{theorem}[\cite{full}, \S11]\label{thm:allranks}
There are sets $\Rel_i$ and maps $\can_i$, $i\ge0$, defined as in Section~\ref{sec:art}, such that IH~1--IH~13 hold for every rank.
\end{theorem}
\idea By Theorem~\ref{thm:reduction} it suffices to have Theorems~A, B and~C at every stage $r\ge2$; these are \cite[Lemma~11.11]{full}, Theorem~\ref{thm:nohigh} and Proposition~\ref{prop:nine}.
We add the idea for the hypothesis which was only mentioned in Section~\ref{sec:reduction}.

\emph{IH~13 for rank $r$} \cite[Lemmas~11.12--11.14, 11.38--11.41]{full}.
Let $A\in\Cycl_{r-1}$ with $A^n\not\equiv1$ in the group of rank $r$.
The form of \cite[Lemma~7.25]{art} which is proved states that $A$ is conjugate in the group of rank $r$ to a word $\widetilde B$ such that either $\widetilde B=XWX^{-1}\in\Can_{r-1}$ with $W$ cyclically reduced and $3\tau$-free of rank $r$, or $\widetilde B\in\Cycl_{r-1}$ and all powers of $\widetilde B$ are $(n-(10\tau+5))$-bounded of rank $r$.
As in ART this is proved by descent on the number $d'(A)$, the maximum over the cyclic shifts $X$ of $A$ of the sum of the $\Lambda_r$-measures of the maximal occurrences of rank $r$ in $X$ of $\Lambda_r$-measure $\ge3\tau+2$ \cite[proof of Lemma~7.25]{art}.
One of three cases holds \cite[Lemma~11.12]{full}, where conjugacy is in the group of rank $r$: all powers of $A$ are $(n-(10\tau+5))$-bounded of rank $r$; or $A$ has a conjugate in $\Cycl_{r-1}$ for which $d'$ is smaller by at least $n-36\tau-16\ge1$; or $A$ has a conjugate $B\in\Can_{r-1}$ which is $(15\tau+6)$-bounded of rank $r$.
In the last case write $B=XWX^{-1}$ with $W$ cyclically reduced.
Either $W$ is $3\tau$-free of rank $r$, or \cite[Lemma~7.23]{art} gives a conjugate of $A$ all of whose powers are $(26\tau+12)$-bounded of rank $r$; here $26\tau+12\le n-(10\tau+5)$ is the inequality $n\ge36\tau+17$ \cite[Lemma~11.13]{full}.
If $\widetilde B=XWX^{-1}$ with $W$ $3\tau$-free of rank $r$, IH~13 follows from \cite[Lemma~7.24]{art}.
If all powers of $\widetilde B$ are $(n-(10\tau+5))$-bounded of rank $r$, their canonical forms of rank $r$ are results of the decision process, the decisions repeat periodically by the form of \cite[Corollary~7.14]{art} proved in \cite[Lemmas~11.38--11.40]{full} from the forms of \cite[Lemma~7.10, Corollary~7.12]{art} mentioned in Section~\ref{sec:splice}, and \cite[Proposition~7.26]{art} is assembled as in ART \cite[Lemma~11.41]{full}.

\smallskip
The passage to $B(m,n)$ is \cite[Section~8]{art}, which is used as printed \cite[\S12]{full}.

\begin{theorem}[cf.~\cite{art}, Proposition~8.2, Corollary~8.7, Theorem~8.1]\label{thm:limit}
For every word $A$ the sequence $\can_i(A)$ is eventually constant; let $\can(A)$ be its limit.
The normal closure of $\bigcup_i\Rel_i$ in $F$ is the normal closure of all $n$-th powers.
Two words $A,B$ are equal in $B(m,n)$ if and only if $\can(A)=\can(B)$.
\end{theorem}
\idea For two words which are canonical of every rank, the left and right unchanged parts $A'$, $B'$ in IH~10 can only become shorter when the rank grows, so they are eventually constant, and by the last clause of IH~10 so is the middle side; an induction on the length gives the first assertion.
For the second, suppose that $W^n$ is not in the normal closure of the relators of any rank.
IH~13 and \cite[Lemma~7.24]{art} give a word $\widetilde A$ whose power $\widetilde A^\tau$ occurs in canonical words of all ranks; then the primitive root $c$ of $\widetilde A$ is cyclically canonical of every rank, and \cite[Lemma~8.5]{art} shows that $c^n$ is a relator of some rank, a contradiction.
The third assertion follows from the first two and IH~8.
\smallskip

\noindent\emph{Proof of Theorem~\ref{thm:main}.}
Let $x_1,x_2$ be two generators.
A cube-free word in $x_1,x_2$ contains no fractional power, of any rank, of $\Lambda$-measure $\ge3$, and $3\le\frac n2-5\tau-2$ $(=162.5$ for $n=449)$.
By IH~4 and induction on the rank it lies in $\Can_i$ for every $i$, and by IH~6 it is its own canonical form.
The prefixes of the Thue--Morse word in $x_1,x_2$ are cube-free \cite{thue}, and they are pairwise different.
By Theorem~\ref{thm:limit} they represent pairwise different elements of $B(m,n)$. \qed

\section{Where to find the details}\label{sec:where}
Table~\ref{tab:where} lists, for each step of the proof, the place in \cite{full}, the results of ART on which it relies directly, and the files of the formalization (Section~\ref{sec:formal}) in the folder \texttt{BurnsideOdd/} of the repository; each file name is to be completed by \texttt{.lean}.
\begin{table}[ht]
\centering\footnotesize
\begin{tabular}{>{\raggedright\arraybackslash}p{0.24\textwidth}>{\raggedright\arraybackslash}p{0.17\textwidth}>{\raggedright\arraybackslash}p{0.20\textwidth}>{\raggedright\arraybackslash}p{0.29\textwidth}}\toprule
Step & \cite{full} & ART & Formalization \\ \midrule
Turns; stable sequences (Section~\ref{sec:art}) & \S3, Lemmas 3.1--3.6 & Lemmas 4.25, 4.42--4.44, 4.59; Prop.~4.54 & \texttt{Turns}, \texttt{RankR}, \texttt{Section71c}, \texttt{FinWide}\\\addlinespace[3pt]
Decision process and $\can_r$ (Section~\ref{sec:art}) & \S4, Lemmas 4.1--4.26 & Lemmas 5.6, 5.12, 5.17, 6.9, 6.12, 6.22; Prop.~5.20 & \texttt{RankR}, \texttt{N37}, \texttt{SideSys}, \texttt{TieBreak3}, \texttt{FloorWide}\\\addlinespace[3pt]
Seam-turned product, copied interval (Lemmas~\ref{lem:seamprod}, \ref{lem:copied}) & \S5, Lemmas 5.3, 5.4, 5.7, 5.12 & Lemmas 4.65, 4.70 & \texttt{FinWide}, \texttt{Sh719}, \texttt{CoreWide}, \texttt{CoreWider}, \texttt{Sp12X}\\\addlinespace[3pt]
Theorem~B (Section~\ref{sec:high}) & \S6, Lemmas 6.1--6.26, Theorem 6.23 & Lemmas 7.4, 7.10; Remark 7.5; Cor.~7.11 & \texttt{Shifts12}, \texttt{Shifts12B}, \texttt{Shifts12C}, \texttt{LemH12XG}, \texttt{LemF12C3}\\\addlinespace[3pt]
Pieces, counting, Case~1 & \S7 & Remark 7.8 & \texttt{Sp12C}, \texttt{Sp12CB}, \texttt{Sp12D}, \texttt{CoreBroadB}, \texttt{Loc4}\\\addlinespace[3pt]
Case~2 & \S8 & --- & \texttt{Sp12VGap}, \texttt{Sp12VHat}, \texttt{Sp12VSmall}, \texttt{Sp12AHSplit}\\\addlinespace[3pt]
Transfer of decisions, Case~3 & \S9 & Lemmas 4.42, 5.10, 5.17 & \texttt{Section71c}, \texttt{Loc4}, \texttt{Sp12D}, \texttt{Sp12YShortGrid}\\\addlinespace[3pt]
Cases~4--9, Theorem~C & \S10, Prop.~10.13 & Lemma 4.25 & \texttt{Sp12URows}, \texttt{Sp12UFinish}, \texttt{Sp12UFinal}, \texttt{Sp12AZSlot}, \texttt{Sp12AZGen}, \texttt{Sp12AOS3}, \texttt{Sp12AZRL}, \texttt{Sp12C}\\\addlinespace[3pt]
Theorem~A (Section~\ref{sec:splice}) & Lemmas 11.7--11.11, 11.27--11.37 & Lemmas 5.10, 7.10, 7.17; Cor.~7.12, 7.16 & \texttt{Splice12}, \texttt{Splice12B}, \texttt{Splice12C}\\\addlinespace[3pt]
Proposition~\ref{prop:719}; IH~10, IH~12 & Lemmas 11.3--11.6, 11.15--11.26 & Lemma 4.7; Prop.~7.19; Cor.~7.20 & \texttt{R557E}, \texttt{Rank2K}--\texttt{Rank2U}, \texttt{FracShapeB}\\\addlinespace[3pt]
IH~13 & Lemmas 11.12--11.14, 11.38--11.41 & Cor.~7.14; Lemmas 7.21--7.25; Prop.~7.26 & \texttt{P725}, \texttt{Section72c}, \texttt{Section72e}, \texttt{IH13B}, \texttt{Final5}\\\addlinespace[3pt]
Reduction (Theorem~\ref{thm:reduction}); all ranks; infinitude & \S11.1, \S12 & Prop.~4.1; Section~8 & \texttt{Splice12C}, \texttt{Final5}, \texttt{Section8b}, \texttt{TowerFull}, \texttt{CubeFree}, \texttt{Odd449}\\ \bottomrule
\end{tabular}
\caption{Where the steps are proved.}\label{tab:where}
\end{table}

\subsection*{Dictionary}
Table~\ref{tab:dict} relates the main terms of \cite{full} to the terms of this paper; the left column is to be used only for reading \cite{full}.
Its notation for the constants also differs: it writes $S$ for the bound $\tau$ on the sides, $E$ for $\varepsilon$ and $\theta$ for $5\tau+3$, and its symbol $\mu$ denotes $n-(8\tau+5)$, whereas here, as in ART, $\mu=n-8\tau-3$.
\begin{table}[ht]
\centering\footnotesize
\begin{tabular}{>{\raggedright\arraybackslash}p{0.40\textwidth}>{\raggedright\arraybackslash}p{0.52\textwidth}}\toprule
In \cite{full} & Here (and in ART) \\ \midrule
rank $i$ (old), rank $r=i+1$ (current) & rank $r-1$, rank $r$\\\addlinespace[1pt]
current root & root of rank $r$\\\addlinespace[1pt]
factor; rotation & subword; cyclic shift\\\addlinespace[1pt]
measure; high & $\Lambda_r$-measure; long occurrence\\\addlinespace[1pt]
high strictly inside the window & long occurrence properly contained in the window\\\addlinespace[1pt]
core; hat & remainder $v'$; the occurrence $\widehat v$\\\addlinespace[1pt]
side bit; $k$-short & subword of a side; $k$-free of rank $r$\\\addlinespace[1pt]
$TT^{-1}$ & maximal cancellation $X\cdot X^{-1}$\\\addlinespace[1pt]
right (left) candidate; configuration & certification or un-certification sequence to the right (left); choice of sides\\\addlinespace[1pt]
label $\ell(j)$ & the sequence $m(j)$\\\addlinespace[1pt]
direct configuration; direct output & occurrences turned by the decision process; its result\\\addlinespace[1pt]
$h$-semicanonical, ceiling $h$ & in $\SCan_{h,r}$\\\addlinespace[1pt]
word hypothesis & in $\Can_{r-1}$ with long occurrences of $\Lambda_r$-measure $\le n-(7\tau+4)$\\\addlinespace[1pt]
instance of product type, of prefix type & product data, prefix data\\\addlinespace[1pt]
selected product, selected triangle & chosen canonical triangle\\\addlinespace[1pt]
$C=PDQ$ & $C=PM_3Q'$, middle $M_3$\\\addlinespace[1pt]
anchor $X=L_0MR_0$ at depth $d$ & seam-turned product $C_1=A_1QB_1\in\SCan_{n-\eta,r}$\\\addlinespace[1pt]
unprepared; prepared & no seam turn; seam turns performed\\\addlinespace[1pt]
last preparatory turn, $w_s=xQ_sy$ & last seam turn, $w_1=xQ_wy$\\\addlinespace[1pt]
stretch $X[pp,qq)$; guard & copied interval $C_1[p_1,p_2)$; bounding occurrence\\\addlinespace[1pt]
old arm; anchored, clipped & inherited segment; complete, truncated\\\addlinespace[1pt]
flank & remainder piece\\\addlinespace[1pt]
protected end; demand & closed end; required number\\\addlinespace[1pt]
tile of type P, S & periodic piece, free piece\\\addlinespace[1pt]
Remark~7.8 data, $Y=wG$, $w=a^ba_0$ & marked cyclic shift $V_0=wG$, $w=a^ma_0$\\\addlinespace[1pt]
mark, complete mark & marked occurrence (contained in the window)\\\addlinespace[1pt]
thick; tight & $m\ge\tau+1$; $V$ cyclically $(\tau+1)$-free of rank $r$\\\addlinespace[1pt]
low window; high window & window containing no long occurrence properly; containing one\\\addlinespace[1pt]
stream & the powers of $V$\\\addlinespace[1pt]
separator & $\tau$-th power of rank $r$\\\addlinespace[1pt]
passing rotation & rigid cyclic shift\\\addlinespace[1pt]
zones $Z_L,Z_R$; bridge & certification segments; middle range\\\addlinespace[1pt]
turned, old, new & kinds (T), (U), (N) of Section~\ref{sec:high}\\\addlinespace[1pt]
strict translates; types & periodic shifts properly contained in the window; shift classes\\\addlinespace[1pt]
splice & splicing, IH~11\\\addlinespace[1pt]
restricted Proposition~7.19 & Proposition~\ref{prop:719}\\\addlinespace[1pt]
$v$, $p$, $t$ & $|V|$, $|a|$, $|a_0|$\\ \bottomrule
\end{tabular}
\caption{Terms of \cite{full} and terms of this paper.}\label{tab:dict}
\end{table}
\FloatBarrier

\section{Formal verification}\label{sec:formal}
Theorem~\ref{thm:main} is formalized in Lean~4 with Mathlib.
The formalization is in the repository \url{https://github.com/ai-math-edu-lab/BurnsideOdd}; the theorem is \texttt{BurnsideOdd.Odd449.burnside\_infinite\_odd\_449}, and it depends only on the axioms \texttt{propext}, \texttt{Classical.choice} and \texttt{Quot.sound}.
In the formalization, with all names relative to the namespace \texttt{BurnsideOdd}, the three statements of Section~\ref{sec:reduction} are \texttt{Final.IH11C} (Theorem~A, for every stage), \texttt{R557.Shifts719} (Theorem~B) and \texttt{R557.Space718} (Theorem~C); the reduction, in the form that these three statements at every stage imply that $B(m,n)$ is infinite (cf.~Theorem~\ref{thm:reduction}), is \texttt{Splice12.audited449}, and the division into the nine cases of Proposition~\ref{prop:nine} is \texttt{Sp12C.lowFalse\_of\_cases}.
The formal statements of Theorems~B and~C quantify in addition over words $A,B\in\Can_r$ of which $A''$ is a prefix and $B''$ a suffix; the statements given here are the instances in which these are the words of the data.
The same repository contains the formal proof of the theorem of ART, \texttt{BurnsideOdd.Odd557.burnside\_infinite\_odd\_557}, with the changes described in Appendix~\ref{app:art}.
The repository contains a description of the formal statements, the list of modules on which each theorem depends, and scripts that check each theorem and print its axioms.

\section{Tools: Lenser and Maidenhead}\label{sec:tools}
Two systems were used in this work.

\emph{Lenser} is an agentic system built by the first author.
It runs several agents based on large language models, each with its own role: a lead agent that plans and coordinates the work, prover agents that develop the arguments, checking agents that try to refute every claimed step independently of the agents that produced it, an agent that writes and compiles the Lean formalization, and agents that search the literature and run computations.
The agents work in a common Obsidian vault, which contains the notes, the drafts of the proofs and two graphs.
The \emph{knowledge graph} links definitions, lemmas, papers, proof attempts and open questions.
The \emph{fact graph} records each statement with its status (proved, conditional or refuted), the statements it depends on, and the place where it is proved; it is used to see at every moment which parts of the proof are complete and which are still open.

\emph{Maidenhead}, co-developed by the third author, is a system for collaboration.
In this work it was used only for communication between the collaborators.

\appendix
\section{Remarks on the paper of Atkarskaya, Rips and Tent}\label{app:art}

References in this appendix are to the numbering of \cite{art} (arXiv:2303.15997v5).
We formalized the proof of Theorem~2.1 of \cite{art} in Lean~4 with Mathlib.
We first tried to formalize the proof as it is printed, and this failed: at several steps the printed argument could not be carried through, and one auxiliary statement is false at rank two.
We supplied the missing arguments and replaced the ones that do not work.
With these changes the theorem of \cite{art} is proved in Lean with the constants of \cite{art}, $\tau=15$ and $n\ge36\tau+17=557$: the theorem \texttt{BurnsideOdd.Odd557.burnside\_infinite\_odd\_557} in \url{https://github.com/ai-math-edu-lab/BurnsideOdd} depends only on the axioms \texttt{propext}, \texttt{Classical.choice} and \texttt{Quot.sound}.
Nothing below affects Theorem~2.1 of \cite{art} or the bound $557$.
We write $\mathrm{Rel}_i$, $\mathrm{Cycl}_i$, $\Lambda_r$ as in \cite{art}.

\subsection{A counterexample at rank two}
Remark~7.8 of \cite{art} states: if $C\in\mathrm{Cycl}_{r-1}$ is primitive and $C^n\notin\mathrm{Rel}_1\cup\dots\cup\mathrm{Rel}_r$, then $C$ cyclically contains $a^\tau$ for some $a$ with $a^n$ a relator, and some cyclic shift of $C$ has the form $C_0=a^ma_0C_1$ with $m\ge\tau$, where either $C_1=1$ or $a^ma_0$ is a maximal occurrence of rank $r$ in $C_1a^ma_0C_1$.
Lemma~7.9 uses this with $a^n\in\mathrm{Rel}_r$.
In this form the remark is false for $r=2$.

\smallskip\noindent\emph{Counterexample.}
Let $x,y$ be letters of two different generators, and let $C=x^\tau y$.
Then $C$ is primitive, since it contains the letter $y$ once.
Every cyclic shift of every power of $C$ is a reduced word whose runs of one letter have length at most $\tau<n/2$, so it is in the normal form of rank one, and $C\in\mathrm{Cycl}_1$.
$C^n\notin\mathrm{Rel}_1$, since the relators of rank one are the $n$-th powers of letters, and $C^n\notin\mathrm{Rel}_2$, since a root of rank two cyclically contains no $\tau$-th power of a non-trivial word \cite[Section~4.3]{art}, while $C$ contains $x^\tau$.
But $C$ cyclically contains no $a^\tau$ with $a^n\in\mathrm{Rel}_2$: if $a^\tau$ is a subword of a power of $C$, then either $|a|=1$, so that $a=x^{\pm1}$ and $a^n\in\mathrm{Rel}_1$, or $|a|\ge2$, and then $|a^\tau|\ge|a|+|C|-1$ and the theorem of Fine and Wilf \cite{fw} shows that $a$ is a cyclic shift of a power of $C$, which is not the root of a relator of rank two.
Hence there is no block $a^ma_0$ as in Remark~7.8.
In the formalization the correct dichotomy at rank two is \texttt{BurnsideOdd.Low.r78\_or\_letter\_two}: a primitive word of $\mathrm{Cycl}_1$ whose $n$-th power is not a relator of rank one or two has the data of Remark~7.8, or it cyclically contains a $\tau$-th power of a letter.

\smallskip\noindent\emph{What it breaks.}
Lemma~7.9 takes the data ``as in Remark~7.8'' and uses the block $a^ma_0$, $a^n\in\mathrm{Rel}_r$, to locate maximal occurrences of rank $r$ in a power $C^N$ and their periodic shifts.
For a period $C=x^\tau y$ at rank two there is no such block, so Lemma~7.9 says nothing, and the arguments that rest on it do not cover such periods: Lemma~7.10 and Corollaries~7.11--7.13 (the control of decisions inside $C^N$), Lemma~7.18, and Proposition~7.19, which gives the canonical triangle hypothesis IH~10 at rank $r$.
Such periods do occur at rank two, as periods of powers in the middle of a product of two canonical words.
The same configuration breaks the last step of Corollary~7.20, ``$\widetilde M_1=xE_1$ is $\tau$-free modulo rank $r$ by Lemma~4.7'': for $V=y^\tau z$ and $E_1$ the word $V^\tau$ without its first letter, $E_1$ is $\tau$-free modulo rank one, while $yE_1=V^\tau$ and $V^n\notin\mathrm{Rel}_1\cup\mathrm{Rel}_2$.
Lemma~4.7 gives the needed claim only for $r\ge3$.
For $r\ge3$ the printed arguments are correct in this respect.
We treat ranks one and two separately: the canonical form of rank one is made explicit (it is the normal form in the free product of cyclic groups of order $n$), the induction carries an invariant for the low ranks (the sides of the canonical triangles of rank one are runs of one letter, so the configuration of Corollary~7.20 does not arise in the construction), and at rank two the periods that cyclically contain a $\tau$-th power of a letter but no $\tau$-th power of a root of rank two get their own argument.

\subsection{Steps whose printed argument is incomplete}
\begin{enumerate}
\item \emph{Lemma~7.18 and Proposition~7.19} (IH~10 at rank $r$).
The words $A_1'$, $B_1'$, and hence $M_3$, are introduced but never fixed.
The reduction to a space $W_1QW_2$ in which $W_1,W_2$ contain no strong separation words is asserted without proof.
The bound of at most $11$ periodic shifts in $V^N$ is only indicated by a reference to Corollary~7.11, which bounds by $3$ only the shifts different from the end members of a certification sequence.
The last case of Lemma~7.18 (Condition~(5); ``Condition~4'' is a misprint) is only sketched.
In the formalization this is replaced, for a subword $V^\tau$ of the middle part, by a bound of $12$ on the number of periodic shifts of an occurrence of $\Lambda_r$-measure at least $5\tau+3$ properly contained in it, proved by a count over zones, and, when there is no such occurrence, by a form of Lemma~7.18 proved case by case.
\item \emph{Lemma~7.10, case $k=1$, and Corollaries~7.11--7.13.}
That the turn of $u_{j+1}$ has the same influence on $u_j$ for all $i\le j\le i+N-2$ is not justified at the last index, where $u_{j+1}$ is no longer a periodic shift of $u_i$; the case $i=0$ is treated only when $C^N$ contains no other $u_j$.
We could prove Corollary~7.12 with $N=7$, and with $N=6$ only in a special case, so that the contexts of Corollary~7.13 and Remark~7.15 lie in $C^{15}$, not in $C^{13}$.
The remark ``since $\tau\ge13$'' is therefore not supported, and this route to IH~11 (Corollary~7.16) needs the full value $\tau=15$.
For smaller $\tau$ a different argument is needed; for $\tau=12$ it is the splicing statement of the present paper.
\item \emph{Lemma~7.25, Case~1} (the descent behind IH~13).
The inequality $d'(L'Q\widetilde R)<d(L'Q\widetilde R)+2\beta$ is not derived; with two occurrences crossing the cut the bound available is $2\beta+2(\tau+1)$, which would cost $n\ge38\tau+19$.
A rearranged descent, with an integer descent measure, gives the induction under the bound $n\ge36\tau+17$ of \cite{art}.
\item \emph{IH~12 at rank $r$} is not verified.
A prefix of a word of $\mathrm{Can}_r$ need not lie in $\mathrm{Can}_r$, so IH~12 is not an instance of IH~10 or of Proposition~7.19 as stated.
We obtain it from a form of Proposition~7.19 that covers prefixes of canonical words.
\end{enumerate}

\subsection{Smaller points}
In Definition~3.6 the sides of a canonical triangle of rank~$i$ should be $\tau$-free modulo rank~$i$, not $i+1$; this is the reading used everywhere else in \cite{art}.
Corollary~7.3 needs the hypothesis that $u$ is neither a prefix nor a suffix of $X^K$, as in Remark~7.2: for $X=(bca)^\tau a$ and $u=(bca)^\tau$ at rank two every periodic shift of $u$ other than $u$ itself is preceded by the letter $a$ and is not maximal.
Corollary~4.8 and Remark~4.4, printed for $r\ge3$ with $\mathrm{Rel}_{r-1}$, hold for $r\ge4$, and for $r=3$ with $\mathrm{Rel}_1\cup\mathrm{Rel}_2$.
In Remark~7.2 the exponent $m=\lfloor\Lambda_a(u)\rfloor$ should be $m-1$.
Lemma~4.70 is quoted in Lemma~6.9 with a weaker threshold for the last turn than the one in its statement, which is the form its proof gives; and turns of $\Lambda_r$-measure between $n$ and $n+\tau$, which occur in the proof of Lemma~4.70, are not covered by Lemma~4.65.
The symbol $\varepsilon_2$ in Lemma~6.22 and in the proof of Lemma~7.10 is not defined and should be read as $\varepsilon=2\tau+1$.

\pubacknowledgements

\end{document}